\documentclass[12pt]{amsart}

\usepackage{amssymb}
\usepackage{amsmath}
\usepackage{mathrsfs}
\usepackage[dvipsnames]{xcolor}
\usepackage[unicode,colorlinks=true,linktocpage=true,citecolor=Emerald,linkcolor=Fuchsia]{hyperref}
\usepackage[capitalise]{cleveref}
\usepackage{microtype}
\usepackage{xspace}
\usepackage{enumitem}
\usepackage{tikz-cd}

\numberwithin{equation}{section}

\newcommand{\clevertheorem}[2]{%
  \newtheorem{#1}[theorem]{#2}%
  \AddToHook{env/#1/begin}{\crefalias{theorem}{#1}}}

\newtheorem{theorem}{Theorem}[section]
\clevertheorem{proposition}{Proposition}
\clevertheorem{corollary}{Corollary}
\clevertheorem{lemma}{Lemma}

\theoremstyle{definition}
\clevertheorem{definition}{Definition}
\clevertheorem{example}{Example}
\clevertheorem{hypothesis}{Hypothesis}

\theoremstyle{remark}
\clevertheorem{remark}{Remark}

\newcommand{\A}{\mathcal{A}}
\newcommand{\B}{\mathcal{B}}
\newcommand{\C}{\mathcal{C}}
\renewcommand{\P}{\mathcal{P}}
\newcommand{\F}{\mathcal{F}}
\newcommand{\E}{\mathcal{E}}
\newcommand{\N}{\mathcal{N}}
\renewcommand{\O}{\mathcal{O}}
\newcommand{\R}{\mathcal{R}}
\newcommand{\Q}{\mathcal{Q}}
\newcommand{\U}{\mathcal{U}}
\newcommand{\Z}{\mathcal{Z}}

\newcommand{\ZZ}{\mathbb{Z}}
\newcommand{\ints}{\ZZ}
\newcommand{\plocints}{\ints_{(p)}}

\renewcommand{\phi}{\varphi}

\newcommand{\sub}{\mathscr{S}}
\newcommand{\defn}{\mathrm{def}}
\newcommand{\ol}[1]{\smash{\overline{#1}}}
\newcommand{\op}{\mathrm{op}}
\newcommand{\id}{\mathrm{id}}
\newcommand{\tr}{\operatorname{tr}}
\newcommand{\pr}{\operatorname{pr}}
\newcommand{\res}{\operatorname{res}}
\newcommand{\incl}{\operatorname{incl}}
\newcommand{\core}{\operatorname{core}}
\newcommand{\ob}{\operatorname{ob}}
\renewcommand{\r}{\operatorname{res}}
\newcommand{\lra}{\longrightarrow}
\newcommand{\xra}{\xrightarrow}
\newcommand{\xlra}[1]{\xrightarrow{\hspace{0.3cm} #1 \hspace{0.3cm}}}
\newcommand{\hra}{\hookrightarrow}

\newcommand{\setmin}{\backslash}
\newcommand{\gen}[1]{\langle #1 \rangle}
\newcommand{\Aut}{\operatorname{Aut}}
\newcommand{\Inn}{\operatorname{Inn}}
\newcommand{\Out}{\operatorname{Out}}
\newcommand{\mods}[1]{#1\text{-mod}}
\newcommand{\Filt}{\operatorname{Filt}}
\newcommand{\Sub}{\operatorname{Sub}}
\newcommand{\inj}{\mathrm{inj}}
\newcommand{\pgrpinj}{p\text{-}\mathsf{Grp}_{\inj}}

\newcommand{\controlled}{\textsf{J}-controlled\xspace}
\newcommand{\Wcontrolled}{\textsf{W}-controlled\xspace}

\newcommand{\higherlim}[2]{\displaystyle\setbox1=\hbox{\rm lim}
	\setbox3=\hbox{$\scriptstyle{#1}$}
	\def\test{#1}\ifx\test\empty
	\mathop{\mathop{\vtop{\baselineskip=5pt\box1}}}\nolimits^{#2}
	\else
	\ifdim\wd1<\wd3
	\mathop{\hphantom{^{#2}}\vtop{\baselineskip=5pt\box1}^{#2}}_{#1}
	\else
	\mathop{\mathop{\vtop{\baselineskip=5pt\box1}}_{#1}}%
	\nolimits^{#2}
	\fi\fi}

\usepackage{silence}
\usepackage[
textwidth=3cm,
textsize=small,
colorinlistoftodos]
{todonotes}

\title{Cohomology of subfunctors of the center functor}
\author{Justin Lynd}
\address{Department of Mathematics, University of Louisiana at Lafayette}
\email{lynd@louisiana.edu}
\thanks{The author was partially supported by NSF Grant DMS-1902152 and Simons Foundation Grant SFI-MPS-TSM-00014188.} 

\begin{document}
\dedicatory{Dedicated to the memory of Jon Alperin}
\maketitle
\begin{abstract}
One proof of existence and uniqueness of centric linking systems for saturated fusion systems is based on a study of the cohomology of the center functor on the centric orbit category of a fusion system. 
We revisit and study this proof more carefully, mainly at odd primes, and offer an increased level of generality for it.
This involves identifying the class of locally acyclic functors and the class of functors controlled with respect to a local family of subconjugacy functors. 
Part of the existing proof involves an interesting filtration of the collection of centric subgroups defined by Chermak using the Thompson subgroup of a finite $p$-group. 
Along the way, we explain what is needed in order to build similar filtrations of the collection of centric subgroups using other conjugacy functors.
As one application we show that if $p$ is odd, then any locally acyclic functor in the torsion-free class generated by the center functor is acyclic. 
\end{abstract}

\section{Introduction}
A saturated fusion system is a category $\F$ with objects the subgroups of a finite $p$-group $S$ and whose morphisms are injective group homomorphisms between subgroups that model conjugation homomorphisms in an ambient finite group $G$ having Sylow $p$-subgroup $S$ (whether or not $G$ actually exists). 
A centric linking system is a rigidification of the fusion system that is more group-like. 
When $\F = \F_S(G)$, it is precisely the structure needed to recover the homotopy type of the Bousfield--Kan $p$-completion of $BG$ \cite[Proposition~1.1]{BrotoLeviOliver2003b}. 
The centric linking system can be viewed as an extension (in the sense of group extensions) of the fusion system by the center functor 
\[
\Z_\F\colon \O(\F^c)^{\op} \to \mods{\plocints},
\]
which sends an $\F$-centric subgroup $P$ to $Z(P)$ and a morphism $\phi \colon P \to Q$ to the composite
\[
Z(Q) \hra Z(\phi(P)) \xra{\phi^{-1}|_{Z(\phi(P))}} Z(P).
\]
There is in this way a corresponding obstruction theory for the existence and uniqueness of centric linking systems that involves $\lim_{\O(\F^c)^{\op}}^3 \Z_\F$ and $\lim_{\O(\F^c)^{\op}}^2 \Z_\F$ analogously to the way that $H^3(G,Z(P))$ and $H^2(G,Z(P))$ obstruct existence and uniqueness of a group extension realizing an outer action $G \to \Out(P)$ \cite[Proposition~3.1]{BrotoLeviOliver2003}. 

One proof of the existence and uniqueness of centric linking systems \cite{Oliver2013, GlaubermanLynd2016}, while using crucial ideas from Chermak's proof \cite{Chermak2013}, proceeds by showing $\lim_{\O(\F^c)^{\op}}^i \Z_\F = 0$ for all $i \geq 2$, and for all $i \geq 1$ when $p$ is odd. 
It is facilitated by Chermak's construction of a special filtration of the collection of $\F$-centric subgroups built using the Thompson subgroup of a finite $p$-group. 
It is further based on a rather complicated inductive argument, which at first glance seems to be tailored explicitly for the center functor itself. 

The main point of this paper is that the inductive argument can be carried out in significantly greater generality.
This allows one to show that many functors related to the center functor likewise have vanishing higher limits, such as $\mho^k\Z_\F$ for $k \ge 1$ (all $p$) or $\Omega_k\Z_\F$ ($p$ odd) as well as $\mho^1\Omega_2\mho^1\Z_\F$, etc. 
Here, for a finite abelian $p$-group $A$ written multiplicatively, $\Omega_k(A)$ and $\mho^k(A)$ are the group theorist's notation for the kernel and image of powering by $p^k$ on $A$, and define endofunctors on the category of finite abelian $p$-groups.

By a $p$-local functor on a small category, we mean a contravariant functor from that category to the category $\mods{\plocints}$ of modules over the $p$-local integers.
Such a functor $M$ is \emph{acyclic} if $\lim^i M = 0$ for all $i \ge 1$.

\begin{theorem}
Let $\F$ be a saturated fusion system on a finite $p$-group $S$ and $M$ a \controlled $p$-local functor on the centric orbit category of $\F$. 
If $M$ is locally acyclic, then $M$ is acyclic. 
\label{main thm}
\end{theorem}

Locally acyclic means roughly that the restriction of $M$ to the centric orbit category of any local subsystem is acyclic, but the definition is slightly more involved in order to preserve the property inductively. 
By a result of Jackowski and McClure, this is satisfied for certain $M$ that locally have contravariant parts of Mackey functors as additive extensions, i.e., are locally ``proto-Mackey'' \cite{JackowskiMcClure1992}. 
The center functor is a prime example of a locally acyclic functor, but we give some related examples in \cref{examples} and plan to give other ones in a sequel to this paper. 

The notion of a \controlled functor also has to do with a cohomological vanishing condition, in degree one, for (a truncation of) the functor $M$ upon restriction to local subsystems. 
In \cref{main thm}, $\mathsf{J} = (J_Q)_{Q \in \F^c}$ is a specific family of subfunctors $J_Q \subseteq \id_{N_\F(Q)_{\ge Q}}$ of the identity functors on the full subcategories of the normalizer fusion systems $N_\F(Q)$ on subgroups of $N_S(Q)$ containing $Q$. 
Namely, for a subgroup $P$ of $N_S(Q)$ containing $Q$, $J_Q(P)$ is the preimage in $P$ of the subgroup of $P/C_P(Z(Q))$ generated by the best offenders in $P/C_P(Z(Q))$ on $Z(Q)$.

In fact, in \cref{sec main} we prove a generalization of \cref{main thm} that makes clear what properties are needed from such a family $\mathsf{W} = (W_Q)_{Q \in \F^c}$ of subfunctors of the identities in order to show that any \Wcontrolled, locally acyclic functor is acyclic. The most important property is that there exists a conjugacy functor $W$ for $\F$, i.e. a subfunctor of the inclusion of the core groupoid of $\F$ into $\F$, such that $W(P) \le W_Q(P)$ for each $Q \in \F^c$ and $Q \le P \le N_S(Q)$, and such that $W$ satisfies three properties. The first two of the properties are familiar: 
\begin{itemize}
\item $W(P) \le Q \le P \implies W(P) = W(Q)$, and
\item $C_P(W(P)) \le W(P)$. 
\end{itemize}
The final property required of the conjugacy functor $W$ is new to this paper and maybe the most interesting. 
It says that a certain directed graph $\Gamma_W^{\F^c}$ built from $W$ and $\F$ needs to be acyclic (no directed cycles); see \cref{filtrations} for the definition of $\Gamma_W^{\F^c}$ and further details.
All three properties are enjoyed by the Thompson subgroup $W = J$ and some related conjugacy functors, like the Baumann subgroup $B$. 

We would like to emphasize that the local family $\mathsf{W}$ and the conjugacy functor $W$ play different and surprisingly loosely coupled roles. 
The conjugacy functor $W$ is used only to filter the collection of $\F$-centric subgroups, while $\mathsf{W}$ is used to define a condition on $M$.
The two are connected merely through the inclusions $W(P) \le W_Q(P)$. 

Because they are based on cohomological vanishing conditions, locally acyclic and \Wcontrolled functors have pretty good formal properties.
The class of locally acyclic functors is closed under extensions and cokernels of monomorphisms, while the class of \Wcontrolled functors is closed under extensions and subfunctors. 
Given a $p$-local functor $M$, we write $\Sub(M)$ for the class of functors isomorphic to a subfunctor of a finite direct sum of copies of $M$, and $\Filt(\Sub(M))$ the class of functors having a finite length filtration with subquotients in $\Sub(M)$. 
At least when $M$ has finite length, which is the case in all our examples, $\Filt(\Sub(M))$ is the smallest ``torsion-free class'' of functors containing $M$ (see, e.g. \cite{AsaiPfeifer2022} and \cite[Lemma~3.1]{MarksStovicek2017} for a proof of the dual statement). 

\begin{theorem}
Let $p$ be an odd prime and $\F$ a saturated fusion system on a finite $p$-group. 
Then every functor in $\Filt(\Sub(\Z_\F))$ is \controlled. 
Thus, every locally acyclic functor in $\Filt(\Sub(\Z_\F))$ is acyclic. 
\label{controlled p odd}
\end{theorem}

As we mentioned earlier, $\Z_\F$ is locally acyclic no matter the prime. 
Indeed $F \circ \Z_\F$ is locally acyclic for any additive endofunctor $F$ of the category of finite abelian $p$-groups and homomorphisms. 
But there exist saturated $2$-fusion systems such that $\Z_\F$ is not \controlled and this is the source of the nonvanishing of $\lim_{\O(\F^c)^{\op}}^1 \Z_\F$ for those $\F$ \cite{Oliver2006,GlaubermanLynd2021,VillarealRigid}. 

The terminology \Wcontrolled was chosen because, at least for $p$-local functors $M$ that preserve monomorphisms (admittedly a very restrictive condition), checking that $M$ is \Wcontrolled ultimately comes down to a question about whether some $p$-local subgroup $N_G(J)$ of $G = \Out_\F(X)$ controls $\Out_\F(X)$-fixed points on $M(X)$ in the sense of \cite{GlaubermanLynd2016}  (i.e. has the same fixed points as $G$ does), where $J$ is generated by some set of quadratic best offenders in $G$ on $Z(X)$, and $X$ is a suitable subgroup of $S$. 

The case $p = 2$ is not seriously addressed in this paper, but we do show for example that $\mho^k\Z_\F$ is locally acyclic and \controlled for any positive integer $k$, and hence is acyclic, and we use this to record a computation of $\lim^i \Omega_k\Z_\F$ when $p = 2$ (whereas $\Omega_k\Z_\F$ is acyclic for $p$ odd by \cref{controlled p odd}). 
This is a shadow of the fact that the normalizer of the Thompson subgroup controls weak closure of $p$-th powers in the center of a Sylow $p$-subgroup, even when $p = 2$ \cite[Theorem~A]{Glauberman1968wc}. 
For more details, see \cref{examples}. 

\section{Background on groups and fusion systems} 
\label{background}

\subsection{Fusion systems} 
\label{fusion systems}

Throughout this paper, $\F$ denotes a fusion system on a finite $p$-group $S$, often assumed saturated but not necessarily so. 
For general background on fusion systems, we usually refer the reader to the standard references \cite{AschbacherKessarOliver2011} and \cite{CravenTheory}, but recall some definitions here that recur often.  

Subgroups of $S$ that are isomorphic in $\F$ are said to be $\F$-\emph{conjugate}, or just \emph{conjugate}. 
A subgroup $P$ of $S$ is \emph{fully $\F$-normalized} if $|N_S(P)| \ge |N_S(P')|$ for all $P'$ conjugate to $P$. 
The following is a standard consequence of the extension axiom that we will use twice. 
\begin{lemma}
Let $\F$ be a saturated fusion system on a $p$-group $S$, and let $P \le Q \le S$.
If $P$ is $\Aut_\F(Q)$-invariant, then there exists a morphism $\phi\colon N_S(Q) \to S$ in $\F$ such that
$\phi(Q)$ and $\phi(P)$ are both fully $\F$-normalized. 
\label{ext axiom twice}
\end{lemma}
\begin{proof}
By the form of the extension axiom given in \cite[I.2.6(c)]{AschbacherKessarOliver2011}, we can find $\alpha\colon N_S(Q) \to S$ with $\alpha(Q)$ fully $\F$-normalized, and then $\beta \colon N_S(\alpha(P)) \to S$
with $\beta\alpha(P)$ fully $\F$-normalized. 
Since $P$ is $\Aut_\F(Q)$-invariant, $\alpha(P)$ is invariant under ${}^\alpha\Aut_\F(Q) = \Aut_\F(\alpha(Q))$, and so $N_S(\alpha(Q)) \le N_S(\alpha(P))$.
This implies $|N_S(\beta\alpha(Q))| \ge |\beta(N_S(\alpha(Q)))| = |N_S(\alpha(Q))|$, and hence that $\beta\alpha(Q)$ is still fully $\F$-normalized. 
\end{proof}

We also need to work with chains $\sigma = (P_0 \le P_1 \le \cdots \le P_n)$ of subgroups of $S$.
This chain is \emph{normal} if $P_i \trianglelefteq P_n$ for each $0 \le i \le n$. 
Its normalizer in $S$ is $N_S(\sigma) = \bigcap_i N_S(P_i)$, which contains $P_n$ if $\sigma$ is normal. 
The normalizer $N_\F(\sigma)$ of $\sigma$ is a fusion subsystem of $\F$ on $N_S(\sigma)$.
For $Q, R \le N_S(\sigma)$, by definition a morphism $\phi \colon Q \to R$ in $\F$ lies in $N_\F(\sigma)$ if there is a morphism $\tilde{\phi}\colon QP_n \to RP_n$ in $\F$ such that the two-sided restriction $\tilde{\phi}|_{Q,R} = \phi$ and $\tilde{\phi}(P_i) = P_i$ for each $i$.
The centralizer is defined similarly, but requires $\tilde{\phi}|_{P_n, P_n}$ to be the identity on $P_n$. 
In the special case $\sigma = (P_0)$ we write $N_\F(P_0)$ for the normalizer and $C_\F(P_0)$ for the centralizer. 
It is a result of Puig \cite[Proposition~2.15]{Puig2006} that if $\F$ is saturated and $P$ is fully $\F$-normalized, then $N_\F(P)$ is a saturated fusion system on $N_S(P)$ (see also \cite[Theorem~I.5.5]{AschbacherKessarOliver2011}). 

Two chains $\sigma$ and $\sigma' = (P_0' \le P_1' \le \cdots \le P_n')$ are $\F$-\emph{conjugate} if there is an isomorphism $\phi \colon P_n \to P_n'$ in $\F$ such that $\phi(P_i) = P_i'$ for each $i$. 
A normal chain $\sigma$ is \emph{fully $\F$-normalized} if $P_0$ is fully $\F$-normalized and either $n = 0$, or inductively $d_0\sigma = (P_1\le \cdots \le P_n)$ is fully $\F$-normalized in $N_\F(P_0)$. 
We record the generalization of Puig's result to normal chains in the next lemma.
\begin{lemma}[{\cite[Proposition~5.3]{Linckelmann2009}}]
If $\F$ is a saturated fusion system and $\sigma$ is a fully $\F$-normalized normal chain of subgroups of $S$, then $N_\F(\sigma)$ is saturated. 
\label{fn chain}
\end{lemma}

A subgroup $P$ is \emph{normal} in $\F$ if $N_\F(P) = \F$ and \emph{central} if $C_\F(P) = \F$. 
The symbol $Z(\F)$ denotes the \emph{center} of $\F$, the largest subgroup of $S$ central in $\F$. 

A subgroup $P$ of $S$ is $\F$-\emph{centric} if $C_S(P') \le P'$ for each $P' \le S$ conjugate to $P$.
Centric subgroups are closed under $\F$-conjugacy and passage to overgroups. 
The collection of $\F$-centric subgroups is denoted by $\F^c$, and this is also used for the corresponding full subcategory of $\F$. 
A fusion system is called \emph{constrained} if it has a normal centric subgroup. 

A subgroup $P$ of $S$ is \emph{weakly $\F$-closed} if $P$ is the only subgroup of $S$ conjugate to $P$.
Thus, if $\F = \F_S(G)$ for a finite group $G$ with Sylow $p$-subgroup $S$, then $P$ is weakly $\F$-closed if and only if $P$ is \emph{weakly closed in $S$ with respect to $G$}, i.e., $P$ is the only $G$-conjugate of $P$ contained in $S$.

For a collection $\R$ of subgroups of $S$, we write $\F^\R$ for the full subcategory of $\F$ with object set $\R$.
When $\R = \sub(S)_{\ge X}$ is the collection of subgroups of $S$ containing a subgroup $X$, we also write $\F_{\ge X}$ for $\F^\R$.

\subsection{Conjugacy functors, subconjugacy functors, and the Thompson subgroup}
\label{Thompson}

Let $\pgrpinj$ be the category of finite $p$-groups and injective group homomorphisms, and let $\core(\pgrpinj)$ be its core groupoid of finite $p$-groups and isomorphisms.
We are interested in subfunctors $W$ defined on certain subcategories $\F$ of these categories. 
\begin{definition}
Let $\F$ be a subcategory of $\pgrpinj$ such that every morphism in $\F$ factors as an isomorphism in $\F$ followed by an inclusion. 
An $\F$-\emph{subconjugacy functor} is a subfunctor of the identity functor on $\F$. 
An $\F$-\emph{conjugacy functor} is a subfunctor of the inclusion functor $\core(\F) \to \F$. 
\label{subconjugacy functor}
\end{definition}

A conjugacy or subconjugacy functor amounts to a choice of subgroup $W(P) \le P$ for each object $P$ such that each morphism $\phi\colon P \to Q$ carries $W(P)$ into $W(Q)$ by restriction.
A conjugacy or subconjugacy functor is in this way uniquely determined by its effect on objects, and we will typically blur the distinction between a subgroup mapping and a functor. 
A subconjugacy functor may be regarded as a conjugacy functor by restricting to isomorphisms. 
Conversely, a conjugacy functor upgrades to a subconjugacy functor if and only if it preserves inclusions: $P \le Q$ implies $W(P) \le W(Q)$. 
Conjugacy functors were introduced by Alperin and Gorenstein \cite{AlperinGorenstein1967} for the $p$-subgroups of a finite group; unlike there, we do not require that $W(P)$ be nontrivial when $P$ is nontrivial. 

A good example of the interaction between conjugacy and subconjugacy functors is the Thompson subgroup of a finite $p$-group. 
There is a functor $d \colon \pgrpinj \to \mathbb{N}$ that sends a finite $p$-group $P$ to the maximum size $d(P)$ of an abelian subgroup of $P$. 
The \emph{Thompson subgroup} is the subgroup $J(P)$ of $P$ generated by the collection $\mathcal{A}(P)$ of abelian subgroups $A$ of $P$ with $|A| = d(P)$. 
Since $J(P)$ is the unique subgroup of $P$ of its isomorphism type, $J$ is a conjugacy functor.
While it is not a subconjugacy functor because it fails to preserve inclusions, it does become one upon restriction to a fiber $d^{-1}(n)$. 
(That is, $\phi(J(P)) \le J(Q)$ for each injection $\phi \colon P \to  Q$ with $d(P) = d(Q)$.) 
It is also \emph{idempotent} $J(J(P)) = J(P)$ and \emph{self-centralizing} $C_P(J(P)) \le J(P)$.
Since $J$ preserves inclusions on the fibers $d^{-1}(n)$ and is idempotent, $J(P) \le Q \le P$ implies $J(P) = J(Q)$. 

\begin{definition}
A conjugacy functor $W$ is 
\begin{enumerate}
\item \label{cf centric} \emph{self-centralizing} if $C_P(W(P)) \le W(P)$ for all $P$,
\item \label{cf idempotent} \emph{idempotent} if $W(W(P)) = W(P)$ for all $P$, 
\item \label{cf iif} \emph{idempotent with (objectwise) interval fibers} if $W(P) \le Q \le P$ implies $W(P) = W(Q)$. 
\end{enumerate}
\label{properties of conjugacy functors}
\end{definition}
As suggested by the terminology, a conjugacy functor satisfies the last condition if and only if it is 
idempotent and each fiber $W^{-1}(P)$ (on objects) is a (generalized) interval: $Q \le R \le T$ and $Q, T \in W^{-1}(P)$ imply $R \in W^{-1}(P)$. 

We have seen that the ordinary Thompson subgroup is self-centralizing and idempotent with interval fibers. 
Several other well-known examples of conjugacy functors have this profile as well, e.g.  Flavell's flavors \cite{FlavellKinfty} of Glauberman's $K^\infty$ subgroup functors \cite[Section~12]{Glauberman1971}.
By taking $F = Z$, the next lemma shows that the Baumann subgroup mapping $B(P) = C_P(ZJ(P))$ is self-centralizing and idempotent with interval fibers. 
The elementary abelian version of the Thompson subgroup $J_e$, where $J_e(P)$ is generated by elementary abelian subgroups of $P$ of maximum rank, is idempotent with interval fibers but need not be self-centralizing. 
By taking $F(P) = P$ or $F = \Omega_1Z$, the lemma also shows that $\widehat{J}_e(P) = J_e(P)C_P(J_e(P))$ and the elementary abelian version $B_e(P) = C_P(\Omega_1ZJ_e(P))$ of the Baumann subgroup are idempotent with interval fibers (and self-centralizing). 

\begin{lemma}
Let $\F$ be a fusion system and $W$ and $F$ be $\F$-conjugacy functors. 
If $W$ is idempotent with interval fibers, then $P \mapsto W(P)C_P(F(W(P)))$ is an $\F$-conjugacy functor that is idempotent with interval fibers.
\label{more iif}
\end{lemma}
\begin{proof}
Set $\widehat{W}(P) = W(P)C_P(FW(P))$ for each $P$. 
We first check that $\widehat{W}$ is idempotent. 
Fix $P$ and let $R = \widehat{W}(P)$. 
Then $W(P) \le R \le P$, so $W(P) = W(R)$ and $FW(P) = FW(R)$. 
Also $R \ge C_P(FW(P))$, so $C_R(FW(P)) = C_P(FW(P))$. 
Hence, 
\[
\widehat{W}(R) = W(R)C_R(FW(R)) =  W(P)C_P(FW(P)) = \widehat{W}(P) = R. 
\]
Therefore, $\widehat{W}\widehat{W} = \widehat{W}$. 

Now suppose $\widehat{W}(P) \le Q \le P$. 
Then $W(P) \le Q \le P$, so $W(P) = W(Q)$ and $FW(P) = FW(Q)$. 
Hence, 
\[
\widehat{W}(Q) = W(Q)C_Q(FW(Q)) \le W(Q)C_P(FW(P)) = \widehat{W}(P)
\]
Applying this argument with $\widehat{W}(Q) \le \widehat{W}(P) \le Q$ and using idempotence we obtain $\widehat{W}(P) = \widehat{W}\widehat{W}(P) \le \widehat{W}(Q)$, and therefore $\widehat{W}(P) = \widehat{W}(Q)$. 
\end{proof}

\subsection{Best offenders and local families of subconjugacy functors}
\label{best offenders}

Let $G$ be a finite group acting faithfully on a finite abelian $p$-group $D$.
A \emph{best offender} is an abelian $p$-subgroup $A$ of $G$ such that $|B||C_D(B)| \le |A||C_D(A)|$ for each subgroup $B$ of $A$.  
In particular, $A$ satisfies $|D| \le |A||C_D(A)|$, obtained by taking $B = 1$, which means that $A$ is an \emph{offender}. 
Two properties of best offenders are particularly important: the property of being a best offender descends to actions on invariant subgroups of $D$, and inclusion-minimal nontrivial best offenders act quadratically on $D$. 

\begin{lemma}
Let $G$ be a finite group acting faithfully on the finite abelian $p$-group $D$, and let $A$ be an abelian $p$-subgroup of $G$.
\begin{enumerate}[label=\textup{(\arabic*)}, ref=\arabic*]
\item \label{dropping} If $A$ is a best offender on $D$, then $A/C_A(E)$ is a best offender on $E$ for each $A$-invariant subgroup $E$ of $D$.
\item \label{timmesfeld} \textup{(Timmesfeld's Replacement Theorem)} Each nontrivial best offender $A$ contains a nontrivial best offender $B$ acting quadratically: $[[D,B],B] = 1$. 
In particular, each minimal under inclusion nontrivial best offender acts quadratically. 
\end{enumerate}
\label{best offender lemma}
\end{lemma}
\begin{proof}
See, for example, \cite[Lemma~2.2(a)]{Oliver2013} for the first, and \cite[Proposition~2.3]{Timmesfeld1982} and \cite[Lemma~3.6]{GlaubermanLynd2016} for the second.
\end{proof}

\begin{lemma}[{\cite[Lemma~2.2(b)]{Oliver2013}}]
If $D$ is a normal abelian subgroup of a finite $p$-group $S$, then for each $A \in \A(S)$, the subgroup $AC_S(D)/C_S(D) \cong A/C_A(D)$ of $S/C_S(D)$ is a best offender on $D$. 
\label{max A best offender}
\end{lemma}

Subgroups generated by invariant subsets of best offenders are important sources of examples of local families of subconjugacy functors. 
For example, let $\F$ be a fusion system on a finite $p$-group $S$, and let $X$ be a normal subgroup of $\F$. 
The group $N_S(X)/C_S(Z(X))$ acts faithfully on the abelian $p$-group $Z(X)$. 
Given $P \in \sub(S)_{\ge X}$, we define $J_X(P)$ to be the preimage in $P$ of the subgroup of $PC_S(Z(X))/C_S(Z(X))$ generated by best offenders on $Z(X)$. 
Any morphism in the full subcategory $\F_{\ge X}$ restricts to leave $X$ and hence $Z(X)$ invariant, so $J_X$ is a subconjugacy functor on $\F_{\ge X}$. 

Performing the above construction as $X$ ranges over the normal subgroups of $\F$, we can contemplate the assignment $X \mapsto J_X$, which has the following properties. 

\begin{lemma}
Let $X \le Y$ be normal subgroups of $\F$. Then
\begin{enumerate}[label=\textup{(\arabic*)}, ref=\arabic*]
\item \label{J_X monotone} if $C_Y(X) \le X$, then $J_X(P) \le J_Y(P)$ for each $P \in \sub(S)_{\ge Y}$, and
\item \label{J subordinate} $J(P) \le J_X(P)$ for each $P \in \sub(S)_{\ge X}$. 
\end{enumerate}
\label{J_X}
\end{lemma}
\begin{proof}
Assume $C_Y(X) \le X$, so that $Z(Y) \le C_Y(X) \le X$ and hence $Z(Y) \le Z(X)$. 
Given a subgroup $A$ of $P$ such that $A/C_A(Z(X))$ is a best offender on $Z(X)$, \cref{best offender lemma}\eqref{dropping} implies that $A/C_A(Z(Y))$ is a best offender on the $A/C_A(Z(X))$-invariant subgroup $Z(Y)$ of $Z(X)$. Thus, $A \le J_Y(P)$, and such subgroups $A$ generate $J_X(P)$. Therefore, $J_X(P) \le J_Y(P)$. 

Since $A/C_A(Z(X))$ is a best offender on $Z(X)$ for each $A \in \A(P)$ by \cref{max A best offender}, we see that $A \le J_X(P)$ for all such $A$, and hence $J(P) \le J_X(P)$.
\end{proof}

\section{Higher limits on orbit categories} 

\subsection{Cohomology of functors on orbit categories}

Throughout this section $\F$ is a saturated fusion system on a finite $p$-group $S$.
We write $\O(\F)$ for the orbit category of $\F$ and $\O(\F^c)$ for the full subcategory on the $\F$-centric subgroups $\F^c$. 
For background on the cohomology of functors on the centric orbit category, we refer to \cite[Section~III.5]{AschbacherKessarOliver2011}.

To begin we recall some of the setup from \cite{Oliver2013} and \cite{GlaubermanLynd2016}. 

\subsubsection{Intervals} 

Let $\sub(S)$ be the poset of subgroups of $S$. 
A collection $\Q \subseteq \sub(S)$ is an \emph{interval} if whenever $P, R \in \Q$ and $P \leq Q \leq R$, then $Q \in \Q$.
The interval $\Q$ is $\F$-\emph{invariant} if it is closed under $\F$-conjugacy. 
For example, the set of $\F$-centric subgroups is an $\F$-invariant interval. 
The set $\sub(S)_{\geq X} \subseteq \sub(S)$ of subgroups containing a fixed subgroup $X \le S$ is an interval, which is $\F$-invariant if and only if $X$ is weakly $\F$-closed. 

In the remainder of this subsection, $\P \subseteq \F^c$ denotes an $\F$-invariant interval with $S \in \P$, so that $\P$ is closed under passing to overgroups, and we state the results for functors on $\O(\F^\P)$. 
The main case is $\P = \F^c$, but we also need the case in which $\F$ is a subsystem of a larger fusion system and $\P$ is the collection of subgroups that are centric in the larger system.

If $\Q$ is an $\F$-invariant interval and $M\colon \O(\F^\P)^\op \to \mods{\plocints}$ is a functor, then the \emph{truncation} $M^\Q$ of $M$ at $\Q$ is the functor with values
\[
M^\Q(P) =
\begin{cases}
M(P) & \text{ if $P \in \Q$, and}\\
0    & \text{ otherwise.} 
\end{cases}
\]
and where $M^{\Q}(\phi) = M(\phi)$ for a morphism $\phi$ between subgroups in $\Q$. 

The following elementary lemma is needed later. 

\begin{lemma}
Let $\Q$ and $\R$ be $\F$-invariant intervals in $\P$ and $M\colon \O(\F^\P)^{\op} \to \mods{\plocints}$ be a functor. 
\begin{enumerate}[label=\textup{(\arabic*)}, ref=\arabic*]
\item \label{overclosed Q} Assume that $S \in \Q$. 
Then restriction to the full subcategory of $\F$ with object set $\Q$ induces an isomorphism of cochain complexes $C^*(\O(\F^\P)^{\op}, M^\Q) \to C^*(\O(\F^\Q)^{\op}, M^\Q|_{\F^\Q})$ and hence an isomorphism on higher limits. 
\item \label{weak initial} 
If $S \notin \R$, then $\lim_{\O(\F^\P)^{\op}} M^\R = 0$. 
\item \label{Q cup R} If $\Q$ and $\R$ are disjoint, if their union is an interval, and if no member of $\Q$ is a subgroup of 
a member of $\R$, then there is a short exact sequence 
\[
0 \to M^\R \to M^{\Q \cup \R} \to M^\Q \to 0
\]
of functors. 
\end{enumerate}
\label{les intervals}
\end{lemma}
\begin{proof}
See the proof of \cite[Lemma~2.6(a)]{GlaubermanLynd2016} for \eqref{overclosed Q}. 
Each object in $\O(\F^\P)^{\op}$ receives a morphism from $S$. 
If $S \notin \R$, then $M^\R(S) = 0$, so there is no nonzero stable element of $M^\R$ and this is the reason for \eqref{weak initial}. Then \eqref{Q cup R} is shown as in \cite[Lemma~1.7]{Oliver2013}. 
\end{proof}

\subsubsection{Atomic filtrations} 

A minimal (nonempty) $\F$-invariant interval is a single $\F$-conjugacy class $X^\F$ of a subgroup $X \le S$. 
Given an $\F$-invariant interval $\Q$, one can always filter it
\[
\varnothing = \Q_0 \subset \Q_1 \subset \Q_2 \subset \cdots \subset \Q_n = \Q,
\]
in such a way that $\Q_{i}\setmin \Q_{i-1} = R_i^\F$ is of this form by inductively choosing $R_i$
of maximal order in $\Q\setmin \Q_{i-1}$.
This has the property that $i \le j$ implies $|R_i| \ge |R_j|$, each $\Q_i$ is closed under passing to overgroups in $\Q$, and there is no morphism in $\F$ from a subgroup in $\Q_i$ to a subgroup in $\Q_j\setmin \Q_i$.
We call such a filtration an \emph{atomic filtration} of $\Q$. 

By an \emph{atomic functor} we mean a functor $\O(\F^\P)^{\op} \to \mods{\plocints}$ that vanishes except on the $\F$-conjugacy class of a subgroup.
The higher limits of atomic functors were first studied by Jackowski, McClure, and Oliver \cite[Sections~5 and~6]{JackowskiMcClureOliver1992II}. 
We refer to \cite[\S III.5]{AschbacherKessarOliver2011} for more details on the following. 

Let $G$ be a finite group and $A$ a $\plocints[G]$-module.
Recall that the $p$-orbit category $\O_p(G)$ of a finite group has objects the $G$-orbits with $p$-subgroup stabilizers, and morphisms the $G$-equivariant maps between orbits.
Equivalently, an object is a $p$-subgroup $P$ of $G$ and a morphism $P \xra{Qg} Q$ is a coset $Qg$ of the target with $gPg^{-1} \le Q$. 
Define a functor
\[
F_A \colon \O_p(G)^\op \to \mods{\plocints}
\]
by $F_A(1) = A$ and $F_A(P) = 0$ for $P \ne 1$. 
Here $F_A(1)$ has the given action of $G = \Aut_{\O_p(G)}(1)$. 
We write $\Lambda^*(G,A) = \lim^*_{\O_p(G)^{\op}} F_A$ for the higher limits of $F_A$. 

\begin{lemma}
If $M\colon \O(\F^\P)^\op \to \mods{\plocints}$ is any functor vanishing except on the $\F$-conjugacy class of a subgroup $Q \in \P$, then $\lim^* M \cong \Lambda^*(\Out_\F(Q), M(Q))$. 
\label{lambda atomic}
\end{lemma}
\begin{proof}
For $\P = \F^c$, this is \cite[Proposition~3.2]{BrotoLeviOliver2003}. 
In general, the extension of $M$ by zero to $\O(\F^c)$ has the same higher limits as $M$ by \cref{les intervals}\eqref{overclosed Q}, applied on $\O(\F^c)$ with $\P$ in the role of $\Q$.
\end{proof}

The $\Lambda$-functors enjoy some well known vanishing results. Here's one of the most important of them. 
\begin{lemma}[{\cite[Proposition~6.1(ii)]{JackowskiMcClureOliver1992II}}]
If $G$ is a finite group with a nontrivial normal $p$-subgroup, then $\Lambda^*(G,M) = 0$ for any $M \in \mods{\plocints[G]}$. 
\label{op lambda vanish}
\end{lemma}

We point out some further consequences of \cref{op lambda vanish} that are needed later. 
The first is a substitute for Case~1 of the proof of \cite[Theorem~3.4]{Oliver2013}. 
\begin{lemma}
Let $M$ be a $p$-local functor on $\O(\F^\P)$ that vanishes except on the $\F$-conjugacy class of a subgroup $Q \in \P$. 
If $Q$ has an $\Aut_\F(Q)$-invariant subgroup $P$ that contains its centralizer in $Q$ but is not $\F$-centric, then $\lim_{\O(\F^\P)^{\op}}^* M = 0$. 
\label{case1 3.4}
\end{lemma}
\begin{proof}
By \cref{ext axiom twice}, we may replace $Q$ (and $P$) by a conjugate and
assume that both $P$ and $Q$ are fully $\F$-normalized.  As $Q$ normalizes $P$,
it normalizes $C_S(P)$, so the product $C_S(P)Q$ is a subgroup.  Now $C_S(P)
\not\le P$ because $P$ is fully $\F$-normalized and not $\F$-centric, whereas
$C_Q(P) \le P$.  Thus $Q < C_S(P)Q$, so $Q < N_{C_S(P)Q}(Q) = QN_{C_S(P)}(Q)$.  This allows us
to choose $g \in C_S(P)\setmin Q$ that normalizes $Q$.  Its conjugation
homomorphism $c_g|_Q$ is not in $\Inn(Q)$, but does lie in $O_p(\Aut_\F(Q))$ by
\cref{centric centralizing}, and hence $O_p(\Out_\F(Q)) \ne 1$.  The conclusion
now follows from \cref{lambda atomic} and \cref{op lambda vanish}. 
\end{proof}

\begin{lemma}
Let $Q \in \P$ and $\Q = \sub(S)_{\ge Q}$. 
Assume $Q$ is normal in $\F$. 
For any $p$-local functor $M$ on $\O(\F^\P)$, the quotient map $M \to M^\Q$ induces an isomorphism $\lim_{\O(\F^\P)^{\op}}^* M \to \lim_{\O(\F^\P)^{\op}}^* M^\Q$. 
\label{Q normal}
\end{lemma}
\begin{proof}
Let $\R = R^\F$ be a conjugacy class in $\P$ with $R \not\ge Q$. 
Since $R$ is centric and $Q$ is normal in $\F$, $\Inn(R) < \Aut_{QR}(R) \trianglelefteq \Aut_\F(R)$, so $\Out_{QR}(R)$ is a nontrivial normal $p$-subgroup of $\Out_\F(R)$, and $\lim^* M^\R = 0$ by \cref{op lambda vanish}.
Choosing an atomic filtration for $\P \setmin \Q$, we see that $\lim^* M^{\P\setmin \Q} = 0$ first, and then $\lim^* M \cong \lim^*M^\Q$ by \cref{les intervals}.
\end{proof}

\subsection{Restriction to local subsystems}
Whenever $\E$ is a subsystem of $\F$ on the subgroup $T$ of $S$ and there is no cause for confusion, we write $\E^\bullet$ for the full subcategory of $\E$ on the $\F$-centric subgroups of $T$.
If $M$ is a $p$-local functor on the centric orbit category of $\F$ and there is similarly no cause for confusion, we write $M|_{\E^\bullet}$ for the restriction of $M$ to $\O(\E^\bullet)^\op$.
Thus $\E^\bullet = \E^\P$ for $\P = \F^c \cap \sub(T)$, which is an $\E$-invariant interval in $\E^c$ closed under passing to overgroups, and so the results above apply to functors on $\O(\E^\bullet)$ when $\E$ is saturated.

The following proposition plays the same role for us as \cite[Lemma~1.12]{Oliver2013}, but we feel both the statement and proof are more natural.
\begin{proposition}
\label{1.12}
Let $\F$ be a saturated fusion system on a $p$-group $S$, let $X \in \F^c$ be a fully $\F$-normalized subgroup of $S$, and let $\E = N_\F(X)$. 
Let $\R \subseteq \F^c$ be an $\F$-invariant interval, and set $\R_X = \R \cap \sub(N_S(X))_{\ge X}$. 
Assume that the inclusion $\E^{\R_X} \hookrightarrow \F^\R$ is an equivalence of categories. 
Then for any functor $M \colon \O(\F^c)^{\op} \to \mods{\plocints}$ vanishing outside $\R$, restriction to $\O(\E^\bullet)^{\op}$ and subsequent truncation at $\R_X$ induce isomorphisms
\[
\higherlim{\O(\F^c)^{\op}}{*} M \xlra{\cong} \higherlim{\O(\E^\bullet)^{\op}}{*} M|_{\E^\bullet} \xlra{\cong} \higherlim{\O(\E^\bullet)^{\op}}{*} (M|_{\E^\bullet})^{\R_X}
\]
\end{proposition}
\begin{proof}
It is easy to see that the induced functor $\O(\E^{\R_X}) \to \O(\F^\R)$ on orbit categories is also an equivalence.
The restriction and truncation functors
\[
\mods{\plocints\O(\F^c)^{\op}} \xlra{-|_{\E^\bullet}} \mods{\plocints\O(\E^\bullet)^{\op}} \xlra{-^{\R_X}} \mods{\plocints\O(\E^\bullet)^{\op}} 
\]
are both exact.
After choosing an atomic filtration of $\R$, we are thus reduced by the five lemma to proving the proposition when $M$ vanishes outside the $\F$-conjugacy class of a subgroup $P \in \R$.
Essential surjectivity of the inclusion functor $\O(\E^{\R_X}) \hookrightarrow \O(\F^\R)$ means we may take $P \in \R_X$ and $P$ fully $\E$-normalized,
and fullness implies $P^\F \cap \R_X = P^\E$ and $\Out_\F(P) = \Out_\E(P)$. 

Decompose $P^\F \cap \E^c$ into a disjoint union of $\E$-conjugacy classes of subgroups $P_1, \dots, P_r$ with each $P_i$ fully $\E$-normalized, and with $P = P_1$. 
Because there is no morphism in $\E$ from $P_i$ to $P_j$ when $i \neq j$, it follows from \cref{les intervals} that $N = M|_{\E^\bullet}$ is a direct sum of $N_i$ for $N_i$ the truncation of $N$ at $P_i^{\E}$.
Thus the restriction map 
\[
\Lambda^*(\Out_\F(P), M(P)) \cong \higherlim{\O(\F^c)^{\op}}{*} M \to 
\bigoplus_i \higherlim{\O(\E^{\bullet})^{\op}}{*} N_i \cong \bigoplus_i \Lambda^*(\Out_\E(P_i),M(P_i))
\]
is the sum of the projections, and the projection on the first summand is the map in cohomology induced by truncation. 

As $\Out_\F(P) = \Out_\E(P_1)$ and $M(P) = M(P_1)$ (and as the isomorphisms of \cref{lambda atomic} for $\F$ and for $\E$ are compatible with restriction), the composite with this first projection is an isomorphism. 
For each $i > 1$, $X \nleq P_i$ since $P^\F \cap \R_X = P^\E$, and hence $\Out_{XP_i}(P_i)$ is a nontrivial normal $p$-subgroup of $\Out_\E(P_i)$. 
So $\Lambda^*(\Out_\E(P_i), M(P_i)) = 0$ for each $i > 1$ by \cref{op lambda vanish}. 
\end{proof}

We next state and prove a result that explains how \cref{1.12} will be applied.
We will say that a subconjugacy functor is \emph{essentially constant on objects} if its image on objects lies in a single isomorphism class. 

\begin{proposition}
Let $\R$ be an $\F$-invariant interval and $W$ a subconjugacy functor on $\F^\R$ that is essentially constant on objects. 
Let $X \in \R$ be fully $\F$-normalized with $W(X) = X$, and set $\R_X = \R \cap \sub(N_S(X))_{\ge X}$. 
Then the inclusion $N_\F(X)^{\R_X} \hookrightarrow \F^\R$ is an equivalence of categories. 
\label{comonad char}
\end{proposition}
\begin{proof}
We may assume that $\R$ is nonempty. 
Since $W$ is a subfunctor of the identity, for each morphism $\phi \colon Q \to R$, we have $W(Q) \le Q$, $W(R) \le R$, and $W(\phi)$ is the two-sided restriction of $\phi$ in $\F$. 
Also $W(W(R)) \le W(R)$ and these subgroups are isomorphic by essential constancy on objects. 
Thus, the hypotheses imply that $W$ is idempotent. 
In particular, as $\R$ is $\F$-invariant, there is some subgroup $X$ with $W(X) = X$ and fully $\F$-normalized. 

Let $R \in \R$, so that $W(R) \le R$. 
Functoriality implies $W(R)$ is $\Aut_\F(R)$-invariant; in particular, $R \le N_S(W(R))$.
By essential constancy and the extension axiom, we may choose $\alpha\colon N_S(W(R)) \to N_S(X)$ such that $\alpha(W(R)) = W(X) = X$.  
Then $X = \alpha(W(R)) = W(\alpha(R)) \le \alpha(R)$ by functoriality. 
This shows the inclusion is essentially surjective. 

The inclusion is faithful, of course. 
To see fullness, let $Q, R \in \R_X$ and let $\phi \colon Q \to R$ be a morphism in $\F$. 
Then by naturality 
\[
\phi(X) = \phi(W(X)) = W(\phi(X)) \le W(\phi(Q)) \le W(R) \ge W(X) = X
\]
and equality holds by essential constancy on objects. 
Thus, $\phi$ is a morphism in $N_\F(X)$. 
\end{proof}

\section{Filtrations from conjugacy functors} 
\label{filtrations}

In this section $\F$ is a fusion system on a finite $p$-group.
In \cite[Section~6]{Chermak2013}, Chermak considered filtrations of the collection of $\F$-centric subgroups of a saturated fusion system built using the Thompson subgroup functor. 
Oliver has shown that existence and uniqueness of linking systems cannot be proved in general by using an atomic filtration \cite{Oliver2018}, so the form of Chermak's filtrations is crucial for the proof. 

The objective of this section is to extract the important features of a Chermak-type filtration in order to make useful filtrations of $\F$-invariant intervals built from other conjugacy functors.
Ultimately it will become clear that the inductive construction of Chermak's filtrations amounts to a way to choose a linear extension of a certain acyclic directed graph $\Gamma_{\bar{J}}^{\F^c}$. 

\subsection{Chermak's \texorpdfstring{$J$}{J}-subgroup filtrations} 
We first review Chermak's filtrations, as presented in the proof of \cite[Theorem~3.4]{Oliver2013}. 

Let 
\[
\varnothing = \Q_0 \subseteq \Q_1 \subseteq \cdots \subseteq \Q_N = \F^c
\]
be a filtration of the collection of $\F$-centric subgroups defined inductively as follows. 
Fix $n \ge 1$ and assume $\Q_{n-1} \subset \F^c$ has been defined. 
Consider the following sets of subgroups: 
\begin{align*}
\U_1^{(n)} &= \{P \in \F^c\setmin \Q_{n-1} \mid d(P) \text{ is maximal}\}\\
\U_2^{(n)} &= \{P \in \U_1^{(n)} \mid |J(P)| \text{ is maximal}\}\\
\U_3^{(n)} &= \{P \in \U_2^{(n)} \mid J(P) \in \F^c\}\\
\U_4^{(n)} &= 
\begin{cases}
\{P \in \U_3^{(n)} \mid |P| \text{ minimal}\} & \text{ if $\U_3^{(n)} \ne \varnothing$; and}\\
\{P \in \U_2^{(n)} \mid |P| \text{ maximal}\} & \text{ if $\U_3^{(n)} = \varnothing$.} \\
\end{cases}
\end{align*}
We suppose $\Q_n$ is the union of $\Q_{n-1}$ together with the set of all overgroups of $\F$-conjugates of some $X_n \in \U_4^{(n)}$. 

Fix for the moment a filtration $(\Q_n)_{n \ge 0}$ as above and $n \ge 1$, set
\[
\R = \R_n = \Q_n\setmin \Q_{n-1},
\]
and choose $X = X_n \in \U_4^{(n)}$ as above. 

\begin{lemma}
If $\U_3^{(n)} = \varnothing$, then $\R = X^\F$. 
If $\U_3^{(n)} \ne \varnothing$, then the Thompson subgroup mapping $J$ restricts to a subconjugacy functor on $\F^{\R}$ with image $X^\F$. 
\label{chermak filt basic alt}
\end{lemma}
\begin{proof}
If $\U_3^{(n)} = \varnothing$, then $\R = X^\F$ is a single conjugacy class since each proper overgroup of a conjugate of $X$ has larger order and so is in $\Q_{n-1}$. 

Suppose now that $\U_3^{(n)} \ne \varnothing$. 
Let $R \in \R$.
By definition of $\Q_n$, some conjugate $Y$ of $X$ is a subgroup of $R$.
Thus, $d(X) = d(Y) \le d(R)$, so equality holds as $X \in \U_1^{(n)}$ (and as $R \notin \Q_{n-1}$).
This shows $d$ is constant on $\R$, so $J$ preserves inclusions in $\R$. 
Then $J(X) \cong J(Y) \le J(R)$, we have $|J(X)| = |J(R)|$ as $X \in \U_2^{(n)}$, and hence $J(Y) = J(R)$. 
Also, $J(X) \in \U_3^{(n)}$ since $\Q_{n-1}$ is closed under passing to overgroups, so $J(X) = X$ by minimality of $|X|$. 
Therefore, $J$ has image in $X^\F \subseteq \R$. 
Since $J$ is functorial on isomorphisms and every morphism in $\F^\R$ factors as an isomorphism in $\F$ followed by an inclusion, $J$ is a subconjugacy functor on $\F^{\R}$. 
\end{proof}

\subsection{\texorpdfstring{$W$}{W}-filtrations}

\begin{definition}
Let $W$ be an $\F$-conjugacy functor and $\Q \subseteq \sub(S)$ an $\F$-invariant interval. 
A $W$-\emph{filtration} of $\Q$ is a sequence of $\F$-invariant intervals 
\[
\varnothing = \Q_0 \subset \Q_1 \subset \Q_2 \subset \cdots \subset \Q_N = \Q,
\]
each closed under passing to overgroups in $\Q$, such that one of the following
holds for each $1 \le n \le N$ and $\R_n = \Q_n\setmin \Q_{n-1}$; either
\begin{enumerate}
\item \label{W preserves} $W$ restricts to a subconjugacy functor on $\F^{\R_n}$ that is essentially constant on objects, or 
\item \label{W atomic} $\R_n = X^\F$ and $W(X) \notin \Q$. 
\end{enumerate}
\label{W-filtration}
\end{definition}
By \cref{chermak filt basic alt}, Chermak's filtrations using the Thompson subgroup are $J$-filtrations of $\F^c$. 
Additionally, note that any atomic filtration of an $\F$-invariant interval $\Q$ is a $W$-filtration for the conjugacy functor $W$ with $W(P) = P$ for each $P$, or for any conjugacy functor $W$ such that $W(Q) \notin \Q$ for each $Q \in \Q$. 

\begin{lemma}
Let $W$ be an $\F$-conjugacy functor and $(\Q_n)$ a $W$-filtration of an $\F$-invariant interval $\Q$. 
If $\R = \Q_n \setmin \Q_{n-1}$ satisfies \cref{W-filtration}\eqref{W preserves}, then for each $P \in \Q$, we have $P \in \R$ if and only if $W(P) \in \R$. 
\label{stable slice}
\end{lemma}
\begin{proof}
Let $P \in \Q$. 
If $P \in \R$, then $W(P) \in \R$ since $W$ restricts to an endofunctor of $\F^{\R}$. 
Conversely, fix $i$ with $P \in \Q_i \setmin \Q_{i-1}$ and $W(P) \in \R$. 
As $W(P) \in \Q$, $\Q_i \setmin \Q_{i-1}$ satisfies \cref{W-filtration}\eqref{W preserves}, so it contains $W(P)$ and $i = n$.
\end{proof}

\subsection{A directed graph}
Consider the following directed graph $\Gamma_W^\Q$ associated to an $\F$-conjugacy functor $W$ and an $\F$-invariant interval $\Q$. 
Its vertices are the $\F$-conjugacy classes $X^\F$ of subgroups $X$ in $W(\Q) \cap \Q$.
There is a directed edge $W(P)^\F \to W(Q)^\F$ for each pair of subgroups $P < Q$ in $\Q$ such that $W(P) \ne W(Q)$ (and such that both of these lie in $\Q$).  
For instance, there is a loop at the vertex $X^\F$ whenever we can find $P < Q$ with $W(P)$ and $W(Q)$ unequal and both conjugate to $X$ in $\F$. 

Recall from \cref{Thompson} that an $\F$-conjugacy functor $W$ is idempotent with interval fibers if 
\begin{equation}
W(P) \le Q \le P \implies W(P) = W(Q)
\label{interval property}
\end{equation}
for each $P, Q \le S$. 
For an $\F$-invariant interval $\Q$, we say that $W$ is \emph{idempotent with interval fibers on $\Q$} if \eqref{interval property} holds for each $P \in \Q$ with $W(P) \in \Q$. 

\begin{lemma}
Let $W$ be an $\F$-conjugacy functor and $\Q$ an $\F$-invariant interval. 
Set
\[
\ol{W}(Q) = 
\begin{cases}
W(Q) & \text{ if $Q, W(Q) \in \Q$;}\\
Q    & \text{ otherwise.}
\end{cases} 
\]
Then $\ol{W}$ defines an $\F$-conjugacy functor. 
Also, if $W$ is idempotent with interval fibers on $\Q$, then $\ol{W}$ is idempotent with interval fibers, and $\Gamma_W^\Q$ is acyclic if and only if $\Gamma_{\overline{W}}^{\Q}$ is acyclic. 
\label{interval acyclic}
\end{lemma}
\begin{proof}
The $\F$-invariance of $\Q$ implies $\ol{W}$ is a conjugacy functor, so assume $W$ is idempotent with interval fibers on $\Q$. 
Let $\ol{W}(P) \le Q \le P$. 
The cases $P \notin \Q$ or $W(P) \notin \Q$  give equality $\ol{W}(P) = Q = P$ from the definition of $\ol{W}(P)$, while $\ol{W}(P) = W(P)$ in the complementary case, where $W(Q) = W(P) \in \Q$ and hence $\ol{W}(Q) = W(Q)$. So $\ol{W}$ satisfies \eqref{interval property}. 

Set $\C = \{Q \in \Q \mid W(Q) \in \Q\}$ and $\N = \Q \setmin \C$.
If $\Gamma_W^\Q$ has a directed cycle then so does $\Gamma_{\overline{W}}^\Q$, since the former is an induced subgraph of the latter on $\F$-conjugacy classes in $W(\C)$. 
Assume that $\Gamma_{\overline{W}}^{\Q}$ has a directed cycle. 
By idempotence of $W$ on $\C$ and the definition of $\ol{W}$, the interval $\Q$ and its partition $\Q = \C \sqcup \N$ are preserved by $\ol{W}$. 
It follows that a witness $P < Q$ to an edge $X^\F \to Y^\F$ in $\Gamma_{\overline{W}}^\Q$ with both $X^\F, Y^\F \subseteq \N$ must have $P, Q \in \N$ as well, and hence $|X| = |\ol{W}(P)| = |P| < |Q| = |\ol{W}(Q)| = |Y|$. 
This implies that some class in our cycle has representative in $W(\C)$. 

It thus suffices to show that $X^\F \to Y^\F$ in $\Gamma_W^\Q$ for a path 
\[
X^\F \to X_1^\F \to \cdots \to X_r^\F \to Y^\F
\]
in $\Gamma_{\overline{W}}^{\Q}$ with $X, Y \in W(\C)$ and $X_i \in \N$. 
By successively replacing $X_r, \dots, X_1, X$ by $\F$-conjugates and using $X_i \in \N$, we can arrange that witnesses to these edges form a chain 
\[
X < X_1 < \cdots < X_r < Q
\]
with $W(Q)^\F = Y^\F$. 
The absence of an edge $X^\F \to Y^\F$ in $\Gamma_W^\Q$ would then give $X = W(X) = W(Q)$, and hence would force $W(X_i) = X$ for each $i$ by \eqref{interval property} for $W$, contradicting the choice of $X_i \in \N$. 
\end{proof}

Recall that a linear extension of a poset is a bijective map $t$ from the poset to a totally ordered set such that $x \le y$ implies $t(x) \le t(y)$.
Equivalently this is a total ordering on the elements of the poset such that the identity map is a map of posets from the original poset to the total order. 
By a linear extension of an acyclic directed graph $\Gamma$ we understand a linear extension $t$ of the reachability poset: the existence of a directed path in $\Gamma$ from vertex $X$ to vertex $Y$ implies $t(X) \le t(Y)$. 

\begin{theorem}
Let $W$ be an $\F$-conjugacy functor and $\Q$ an $\F$-invariant interval. 
Then $\Q$ has a $W$-filtration if and only if $W$ is idempotent with interval fibers on $\Q$ and $\Gamma_W^\Q$ is acyclic. 
\label{W filtration sufficiency}
\end{theorem}
\begin{proof}
Assume first that $\Q$ has a $W$-filtration $(\Q_n)_{0 \le n \le N}$. 
Let $P \in \Q$ with $W(P) \in \Q$. 
Fix $1 \le n \le N$ with $P \in \R_n = \Q_n\setmin \Q_{n-1}$. 
As $W(P) \in \Q$, we are in the situation of \cref{W-filtration}\eqref{W preserves}, so $W$ restricts to an endofunctor on $\F^{\R_n}$. 
Hence, $W(P) \le Q \le P$ implies $W(W(P)) \le W(Q) \le W(P)$, a chain of inclusions in $\R_n$, so equality holds as $W$ is essentially constant on objects.
This shows $W$ is idempotent with interval fibers on $\Q$. 

We next show that $\Gamma_W^\Q$ is acyclic. 
For each $Q \in \Q$ let $\sigma(Q)$ be the number of indices $i$ with $Q \in \Q_i$. 
Then $\sigma$ determines a functor $\F^\Q \to \mathbb{N}$: it is constant on $\F$-conjugacy classes (by $\F$-invariance of $\Q$) and $\sigma(P) \le \sigma(Q)$ for each inclusion $P \le Q$ (by overgroup closure of each $\Q_i$). 
Additionally, $\sigma(Q) = \sigma(W(Q))$ whenever $W(Q) \in \Q$, because $\sigma$ is constant on each $\R_n$, and $W$ restricts to an endofunctor 
on $\F^{\R_n}$ for the $\R_n$ containing $Q$ by \cref{W-filtration}\eqref{W preserves}. 

Consider a potential directed cycle 
\[
X_1^\F \to X_2^\F \to \cdots \to X_r^\F \to X_1^\F
\]
in $\Gamma_W^\Q$.
For indices taken mod $r$, let $P_i < Q_i$ be a witness to the edge $X_i^{\F} \to X_{i+1}^{\F}$.
As $W(Q_i)$ and $W(P_{i+1})$ are both conjugate to $X_{i+1}$, we have
\[
\sigma(P_i) \le \sigma(Q_i) = \sigma(W(Q_i)) = \sigma(W(P_{i+1})) = \sigma(P_{i+1}) \le \sigma(Q_{i+1}),
\]
and so all witnesses lie in the same $\R_n$.
Then $W(P_1)^\F = W(Q_1)^\F$ as $W$ is essentially constant on objects, 
and $W(P_1) \le W(Q_1)$ as $W$ preserves inclusions on $\R_n$.
Thus, $W(P_1) = W(Q_1)$ contradicting our choice of witness for the first edge.

Conversely, assume $W$ is idempotent with interval fibers on $\Q$ and $\Gamma_W^\Q$ is acyclic. 
Then $\ol{W}$ is idempotent with interval fibers and $\Gamma_{\overline{W}}^\Q$ is acyclic by \cref{interval acyclic}. 
Choose a linear extension of the opposite of $\Gamma_{\overline{W}}^{\Q}$, a total ordering $X_1^\F, \dots, X_n^\F$ of the vertices such that $i \ge j$ in the presence of an edge $X_i^\F \to X_j^\F$. 
The fibers $\R_i \overset{\defn}{=} \ol{W}^{-1}(X_i^{\F}) \cap \Q$ of $\ol{W}|_{\Q}$ are $\F$-invariant intervals that partition $\Q$, by \eqref{interval property} for $\ol{W}$ and since $\Gamma_{\overline{W}}^\Q$ has no loop. 
For each $1 \le i \le n$, let $\Q_i$ be the union of the $\R_j$ for $j \le i$. 

We claim $\varnothing = \Q_0 \subset \Q_1 \subset \cdots \subset \Q_n$ is a $W$-filtration.
If $X_i = W(X_i) \in \Q$, then $\R_i$ satisfies \cref{W-filtration}\eqref{W preserves} by \eqref{interval property} and since $\Gamma_W^\Q$ has no loop. 
If $W(X_i) \notin \Q$, then $\R_i = X_i^\F$ by the definition of $\ol{W}$ so \eqref{W atomic} holds in this case.
Thus, it remains to show that $\Q_i$ is closed under passing to overgroups in $\Q$.
Fix $P \in \R_j$ and $Q \in \R_i$ with $P \le Q$.
If $\ol{W}(P) \ne \ol{W}(Q)$ then $i \le j$ by choice of total order, whereas if $\ol{W}(P) = \ol{W}(Q)$ then $Q \in \ol{W}^{-1}(X_j^{\F}) \cap \Q = \R_j$, so $i = j$.
\end{proof}

\begin{lemma}
Let $W$ be idempotent with interval fibers and $\Q$ an $\F$-invariant interval. 
Then $\Gamma_W^\Q$ is acyclic if and only if there is a totally ordered set $T$ and a functor $\sigma\colon \F^{\Q \cap W^{-1}(\Q)} \to T$ such that, for each inclusion $P \le Q$, we have $\sigma(P) = \sigma(Q)$ if and only if $W(P) = W(Q)$. 
\label{tot ord}
\end{lemma}
\begin{proof}
If $\Gamma_W^\Q$ is acyclic, then take $\sigma(P)$ to be $t(W(P)^\F)$ where $t$ is a linear extension of $\Gamma_W^\Q$.
By construction, $\sigma$ is constant on $\F$-conjugacy classes.
Let $P \le Q$. 
If $W(P) = W(Q)$, then of course $\sigma(P) = \sigma(Q)$. 
In case $W(P) \ne W(Q)$, there is a (non-loop) edge $W(P)^\F \to W(Q)^\F$ of $\Gamma_W^\Q$, so $\sigma(P) < \sigma(Q)$ by the definition of a linear extension. 
Thus, $\sigma$ is a functor with the required property.

Conversely, suppose given $\sigma$ and an edge $X^\F \to Y^\F$ in $\Gamma_W^\Q$ with witness $P < Q$.
Then $W(P) \ne W(Q)$, so $\sigma(P) < \sigma(Q)$ by assumption on $\sigma$. 
As $W$ is idempotent, the assumption also gives that $\sigma(P) = \sigma(W(P))$ and $\sigma(Q) = \sigma(W(Q))$.  
Finally, 
\[
\sigma(X) = \sigma(W(P)) = \sigma(P) < \sigma(Q) = \sigma(W(Q)) = \sigma(Y),
\]
since $\sigma$ is constant on $\F$-classes. 
This shows $\sigma$ increases strictly along a directed edge, and hence $\Gamma_W^\Q$ can have no directed cycle. 
\end{proof}

\begin{example}
\label{acyclic graph examples} 
The assignment $\sigma(P) = (d(P), |J(P)|)$ determines a functor $\F \to \mathbb{N} \times \mathbb{N}$, in lexicographic ordering, such that $\sigma(P) = \sigma(Q)$ if and only if $J(P) = J(Q)$ for each inclusion $P \le Q$.
By the lemma, $\Gamma^\Q_{J}$ is acyclic for any $\F$-invariant interval $\Q$. 
Similarly, $P \mapsto (\operatorname{rk}_p(P), |J_e(P)|)$ works to show that $\Gamma_{J_e}^\Q$ is acyclic independently of $\Q$.  

To get some more examples, suppose $W$ is an $\F$-conjugacy functor idempotent with interval fibers, $\widehat{W}(P) = W(P)C_P(FW(P))$ is as in \cref{more iif}, and $\sigma\colon \F \to T$ is as in \cref{tot ord}. 
The map $\widehat{\sigma}\colon \F \to T \times \mathbb{N}$ given by $\widehat{\sigma}(P) = (\sigma(P), |\widehat{W}(P)|)$ then works to show that $\Gamma_{\widehat{W}}^{\Q}$ is acyclic, as the reader can easily check. 
\end{example}


\section{Locally acyclic and controlled functors}
\label{sec main} 

In this section we prove a version of Theorem~\ref{main thm}, allowing for filtrations potentially based on conjugacy functors other than the Thompson subgroup.
The theorem involves two properties that a functor $M \colon \O(\F^c)^{\op} \to \mods{\plocints}$ might enjoy: the properties of being locally acyclic and of being controlled by a local family of subconjugacy functors.
We introduce these next, postponing additional discussion of them to \cref{examples}. 

\begin{definition}
Let $X$ be a normal subgroup of $\F$. 
A functor $M\colon \O(\F^c)^{\op} \to \mods{\plocints}$ is \emph{locally acyclic over} $X$ if for each fully $\F$-normalized normal chain $\sigma = (Q_0 \le \cdots \le Q_m)$ of $\F$-centric subgroups such that $X \le Q_0$, the restriction $M|_{N_\F(\sigma)^{\bullet}}$ is acyclic.
\label{locally acyclic}
\end{definition}
Here and in the next two definitions, we omit ``over $X$'' when $X$ is the trivial subgroup.

The notion of a controlled functor is subsidiary to a collection of subconjugacy functors on (quotients of) local subsystems, which we formalize as follows. 

\begin{definition}
Let $X$ be a normal subgroup of $\F$. 
A \emph{local family of subconjugacy functors over} $X$ is a family 
\[
\mathsf{W} = (W_Q)
\]
of subconjugacy functors $W_Q$ on $N_\F(Q)_{\ge Q}$, one for each $\F$-centric subgroup $Q$ containing $X$. 

A family $\mathsf{W}$ is \emph{monotone} over $X$ if for each normal chain $\sigma
= (Q_0 \le \cdots \le Q_m)$ of $\F$-centric subgroups with $X \le Q_0$, we have
\[
W_{Q_0}(P) \le W_{Q_1}(P) \le \cdots \le W_{Q_m}(P)
\]
for each $P \in \sub(N_S(\sigma))_{\ge Q_m}$. 

Finally, an $\F_{\ge X}$-conjugacy functor $W$ is \emph{subordinate} to a family $\mathsf{W}$ over $X$ if for each $\F$-centric subgroup $Q$ containing $X$ and each $P \in \sub(N_S(Q))_{\ge Q}$, we have $W(P) \le W_Q(P)$. 
\label{local family}
\end{definition}

\begin{example}
\label{family J}
Let $\mathsf{J} = (J_Q)_{Q \in \F^c}$ with $J_Q$ as in \cref{best offenders}. Namely, for a subgroup $P$ of $N_S(Q)$ containing $Q$, $J_Q(P)$ is the preimage in $P$ of the subgroup of $P/C_P(Z(Q))$ generated by the best offenders in $P/C_P(Z(Q))$ on $Z(Q)$. 
It follows from \cref{J_X}\eqref{J_X monotone} that $\mathsf{J}$ is a monotone local family of subconjugacy functors over $1$, and from \cref{J_X}\eqref{J subordinate} that the Thompson subgroup $J$ is subordinate to $\mathsf{J}$. 
Also, $J_Q$ is clearly idempotent for each $Q$, which will be needed for applications (see, e.g., \cref{main prehyp}).
\end{example}

\begin{definition}
Let $X$ be a normal subgroup of $\F$ and $\mathsf{W} = (W_Q)$ a local family of subconjugacy functors over $X$. 
A functor $M\colon \O(\F^c)^{\op} \to \mods{\plocints}$ is \emph{\Wcontrolled over} $X$ if for each fully $\F$-normalized normal chain $\sigma = (Q_0 \le \cdots \le Q_m)$ of $\F$-centric subgroups with $X \le Q_0$, either $\lim^1 (M|_{N_\F(\sigma)^{\bullet}})^\R = 0$ for the interval 
\[
\R = \{P \in \sub(N_S(\sigma))_{\ge Q_m} \mid W_{Q_m}(P) = Q_m\},
\]
or else $N_S(\sigma) \in \R$. 
\label{W controlled}
\end{definition}

\begin{remark}
Let $\mathsf{W}$ be a local family of subconjugacy functors for $\F$ over the normal subgroup $X$ of $\F$. 
Let $\E = N_\F(Y)$ on $T = N_S(Y)$ for a fully $\F$-normalized $\F$-centric subgroup $Y \ge X$. 
Then $\mathsf{W}|_{\sub(T)_{\ge Y}}$ is a local family of subconjugacy functors for $\E$ over $Y$, which is monotone if $\mathsf{W}$ is. 

We can extend $\mathsf{W}|_{\sub(T)_{\ge Y}}$ to a local family of subconjugacy functors for $\E$ over $X$ by defining $W_Q(P) = Q$ for each $Q \in \E^c$ containing $X$ but not $Y$ and each $P \in \sub(N_T(Q))_{\ge Q}$. 
Again, it is easy to see that this extension is monotone if $\mathsf{W}$ is, and consists of idempotent functors if $\mathsf{W}$ does. 

These facts will be needed in \cref{locally acyclic controlled inductive} and \cref{3.3 general fusion}, respectively.
\label{res local subconj}
\end{remark}

In order to proceed toward the proof of \cref{main thm}, we first need to check that the local acyclicity and \Wcontrolled conditions are suitably preserved under restriction to local subsystems. 

\begin{lemma}
Let $\F$ be a saturated fusion system on a $p$-group $S$, let $X$ be a normal subgroup of $\F$, let $Y$ be a fully $\F$-normalized $\F$-centric subgroup of $S$ with $X \le Y$, and set $\E = N_\F(Y)$, a saturated fusion system on $T = N_S(Y)$. 
Fix functors $M\colon \O(\F^c)^{\op} \to \mods{\plocints}$ and $L \colon \O(\E^c)^{\op} \to \mods{\plocints}$ such that $M|_{\E^\bullet} \cong L|_{\E^{\bullet}}$. 
\begin{enumerate}[label=\textup{(\arabic*)}, ref=\arabic*]
\item \label{locally acyclic inductive} If $M$ is locally acyclic over $X$, then $L$ is locally acyclic over $Y$. 
\item \label{controlled inductive} For each local family $\mathsf{W} = (W_Q)$ of subconjugacy functors over $X$, if $M$ is \Wcontrolled over $X$, then $L$ is $\mathsf{W}|_{\sub(T)_{\ge Y}}$-controlled over $Y$. 
\end{enumerate}
\label{locally acyclic controlled inductive}
\end{lemma}

\begin{proof}
Let $\sigma = (Q_0 \le \cdots \le Q_m)$ be a fully $\E$-normalized normal chain of $\E$-centric subgroups such that $Y \le Q_0$. 
Thus, each $Q_i$ is $\F$-centric. 
The chain $\sigma^+ = (Y \le Q_0 \le \cdots \le Q_m)$ is fully $\F$-normalized by definition. 
Also $R \overset{\defn}{=} N_S(\sigma^+) = N_T(\sigma)$ and $\N \overset{\defn}{=} N_\F(\sigma^+) = N_\E(\sigma)$ by definition of the normalizer of a chain. 

Write $L_0$ for the restriction of $L$ to the full subcategory $\N^\circ$ of $\N$ on the $\E$-centric subgroups of $R$, and $M_0$ for the restriction of $M$ to the full subcategory $\N^\bullet$ of $\N$ on the $\F$-centric subgroups of $R$. 
Observe that for each $\N$-invariant interval $\R \subseteq \ob(\N^\bullet) = \sub(R) \cap \F^c$, the restriction to $\O(\N^\bullet)^{\op}$ induces an isomorphism 
\begin{equation}
\higherlim{\O(\N^\circ)^{\op}}{*} L_0^\R \xlra{\cong} \higherlim{\O(\N^\bullet)^{\op}}{*} L_0^\R|_{\N^\bullet}. 
\label{res N bullet}
\end{equation}
by \cref{les intervals}\eqref{overclosed Q} applied with $\ob(\N) \cap \F^c$ in place of $\Q$ and $L_0^\R$ in place of $M$. 
Moreover, 
\begin{equation}
L_0|_{\N^\bullet} \cong M_0 
\label{L0 agree M0}
\end{equation}
by assumption, since $\N^\bullet \subseteq \E^\bullet$. 

\medskip 
\noindent
\eqref{locally acyclic inductive}: 
Assume that $M$ is locally acyclic over $X$. 
Thus, $M_0$ is acyclic, and we wish to show that $L_0$ is acyclic. 
Set $\R = \sub(R)_{\ge Y} \subseteq \ob(\N^\bullet)$, so that $\R$ is an $\N$-invariant interval with $R \in \R$. 
As such, \cref{Q normal} applies to give that $M_0^\R$ is acyclic. 
By \eqref{res N bullet} and \eqref{L0 agree M0}, $L_0^\R$ is acyclic. 
Finally applying \cref{Q normal} again, but this time for $L_0$, we see that $L_0$ is acyclic. 

\medskip
\noindent 
\eqref{controlled inductive}:
Assume $M$ is \Wcontrolled, and let $\R = \{P \in \sub(R)_{\ge Q_m} \mid W_{Q_m}(P) = Q_m\}$. 
Then $\R \subseteq \ob(\N^\bullet)$ is an $\N$-invariant interval. 
By \eqref{L0 agree M0}, $L_0^\R|_{\N^\bullet} = (L_0|_{\N^\bullet})^{\R} \cong M_0^\R$, so 
\eqref{res N bullet} applied with $* = 1$ gives us that $L$ is $\mathsf{W}|_{\sub(T)_{\ge Y}}$-controlled over $Y$. 
\end{proof}

\begin{hypothesis}
$\F$ is a saturated fusion system on a finite $p$-group $S$ and $\mathsf{W} = (W_Q)_{Q \in \F^c}$ is a monotone local family of idempotent subconjugacy functors. 
\label{main prehyp}
\end{hypothesis}

\begin{hypothesis}
\cref{main prehyp} holds and there exists an $\F$-conjugacy functor $W$ subordinate to $\mathsf{W}$ such that
\begin{enumerate}[label=\textup{(W\arabic*)}, ref=W\arabic*]
\item \label{iif} $W$ is idempotent with interval fibers,
\item \label{gamma acyc} $\Gamma_W^{\F^c}$ has no directed cycles, and
\item \label{centric} $W$ is self-centralizing. 
\end{enumerate}
\label{main hyp}
\end{hypothesis}

In the remaining results of this section, whenever we are given a fusion system $\F$ on $S$ with normal subgroup $X$ and an $\F_{\ge X}$-conjugacy functor $W$, we write $W^{-1}(\R) = \R$ for an $\F$-invariant interval $\R \subseteq \sub(S)_{\ge X}$ to mean that both $\R$ and its complement are stable under $W$; that is, for all $P \in \sub(S)_{\ge X}$, we have $P \in \R$ if and only if $W(P) \in \R$.

\begin{lemma}
Let $X$ be a normal subgroup of $\F$, let $\mathsf{W}$ be a local family of subconjugacy functors over $X$, and let $W$ be an $\F_{\ge X}$-conjugacy functor that is idempotent with interval fibers and subordinate to $\mathsf{W}$. 
Let $\R \subseteq \F^c \cap \sub(S)_{\ge X}$ be an $\F$-invariant interval with $W^{-1}(\R) = \R$. 
Then $W_Q^{-1}(\R_Q) = \R_Q$ for each $Q \in \R$, where $\R_Q = \R \cap \sub(N_S(Q))_{\ge Q}$. 
\label{stable transfer}
\end{lemma}
\begin{proof}
Let $Q \in \R$ and $P \in \sub(N_S(Q))_{\ge Q}$. 
If $P \in \R_Q$, then $Q \le W_Q(P) \le P$, so $W_Q(P) \in \R_Q$ as $\R_Q$ is an interval. 
Conversely, assume $W_Q(P) \in \R_Q$. 
Since $W$ is subordinate to $\mathsf{W}$, we have $W(P) \le W_Q(P) \le P$, and so $W(W_Q(P)) = W(P)$. 
Hence $W(P) \in \R$, and so $P \in \R_Q$, as $W^{-1}(\R) = \R$. 
\end{proof}

The following proposition generalizes \cite[Proposition~3.11]{GlaubermanLynd2016}, and the proof follows the same inductive argument, which goes back to \cite[Proposition~6.11]{Chermak2013} and \cite[Proposition~3.3]{Oliver2013}.

\begin{proposition}
Assume \cref{main prehyp} and that $\F$ is constrained with normal centric subgroup $X$. 
Let $M\colon \O(\F^c)^{\op} \to \mods{\plocints}$ be any functor that is \Wcontrolled and locally acyclic over $X$.
For each $\F$-invariant interval $\R \subseteq \sub(S)_{\geq X}$ with $W_X^{-1}(\R) = \R$, the functor $M^\R$ is acyclic.
\label{3.3 general fusion}
\end{proposition}
\begin{proof}
Suppose on the contrary that there is a tuple $(\F,S,X,\mathsf{W},\R,i,M)$ with $i \ge 1$ and $\lim^i_{\O(\F^c)^{\op}} M^\R \neq 0$. 
Fix a counterexample for which the four tuple $(i, |\F|, |S/X|, |\R|)$ is minimal in the lexicographic ordering.
The proof involves three reductions. 
Let $Y$ be a fully $\F$-normalized subgroup that is minimal under inclusion in $\R$. 

\medskip
\noindent
\textit{Step 1:} Let 
\[
\R' = \{P \in \R \mid W_X(P) \text{ is $\F$-conjugate to $Y$}\} \quad \text{ and } \quad \Q' = \R \setmin \R'. 
\]
In this step we show $\R = \R'$. 
As $W_X$ is idempotent, the intervals $\R'$ and $\Q'$ are $\F$-invariant with $W_X^{-1}(\R') = \R'$ and $W_X^{-1}(\Q') = \Q'$, and $\R'$ is not empty (it contains $Y$). 
Thus, $\lim^i M^{\Q'} = 0$ by minimality of $|\R|$.
Since $\lim^i M^\R \ne 0$ by assumption, it follows from the long exact sequence of \cref{les intervals}\eqref{Q cup R} that $\lim^i M^{\R'} \ne 0$, and then that $\R' = \R$ by minimality of $|\R|$. 

\medskip
\noindent
\textit{Step 2:} We show that $Y = X$ and $\R = \{P \in \sub(S)_{\ge X} \mid W_X(P) = X\}$. 
For this purpose let $\E = N_\F(Y)$ and $T = N_S(Y)$, and set $\R_Y = \R \cap \sub(N_S(Y))_{\ge Y}$. 

Since $X$ is normal and $W_X^{-1}(\R) = \R$, $W_X$ is a subconjugacy functor on $\F^\R$. 
As $Y$ is minimal under inclusion in $\R$, $W_X(Y) = Y$. 
Finally, Step 1 shows $W_X$ is essentially constant on objects.
This implies that 
\[
\R_Y = \{P \in \R \mid W_X(P) = Y\}. 
\]
and that the hypotheses of \cref{comonad char} hold. 
By \cref{comonad char} and \cref{1.12}, restriction followed by truncation induces an isomorphism 
\[
\higherlim{\O(\F^c)^{\op}}{*} M^\R \cong \higherlim{\O(\E^\bullet)^{\op}}{*} (M|_{\E^\bullet})^{\R_Y}.
\]

Let $L\colon \O(\E^c)^\op \to \mods{\plocints}$ be the extension of $M|_{\E^\bullet}$ by zero on the $\E$-invariant interval $\E^c\setmin \E^\bullet$.
Then $L|_{\E^\bullet} = M|_{\E^\bullet}$ by construction. 
As $M$ is \Wcontrolled and locally acyclic over $X$ and $X \le Y$, 
$L$ is \Wcontrolled and locally acyclic over $Y$ by \cref{locally acyclic controlled inductive}. 
Now \cref{les intervals}\eqref{overclosed Q} (with $\E^\bullet$ in place of $\Q$) implies that $L^{\R_Y}$ has the same cohomology in all degrees as $L^{\R_Y}|_{\E^\bullet} = (L|_{\E^\bullet})^{\R_Y} = (M|_{\E^{\bullet}})^{\R_Y}$. 
Thus,
\[
\higherlim{\O(\E^c)^{\op}}{*} L^{\R_Y} \cong \higherlim{\O(\E^\bullet)^{\op}}{*} (M|_{\E^\bullet})^{\R_Y} \cong \higherlim{\O(\F^c)^{\op}}{*} M^\R.
\]

By the monotonicity of $\mathsf{W}$ in \cref{main prehyp}, $W_X$ is subordinate to $\mathsf{W}$ as a family over $X$, and $W_X$ is idempotent with interval fibers since it is an idempotent subconjugacy functor. 
So $W_Y^{-1}(\R_Y) = \R_Y$ by \cref{stable transfer}. 

By \cref{res local subconj} (with $1$ in the role of $X$), \cref{main prehyp} holds for $\E$ and the extension $\mathsf{W}'$ of $\mathsf{W}|_{\sub(T)_{\ge Y}}$ to a local family over $1$, and $L$ is $\mathsf{W}'$-controlled over $Y$. 
Thus, the tuple $(\E,T,Y,\mathsf{W}',\R_Y,i,L)$ is another counterexample to the proposition. 
Hence, $\E = \F$, $Y = X$, and $\R = \{P \in \sub(S)_{\ge X} \mid W_X(P) = X\}$. 

\medskip
\noindent
\textit{Step 3}: We show $i = 1$ and complete the proof.
Considering the chain $\sigma = (X)$ of length one and the local acyclicity of $M$ over $X$, we see that $M$ is acyclic, as is the quotient functor $M^{\sub(S)_{\ge X}}$ by \cref{Q normal}. 
This allows us to assume $\R$ is a proper subinterval of $\sub(S)_{\ge X}$, and hence $S \notin \R$. 
Let $\Q = \sub(S)_{\ge X}\setmin \R$.
Apply \cref{les intervals}\eqref{Q cup R} to get a short exact sequence $0 \to M^\R \to M^{\Q \cup \R} \to M^{\Q} \to 0$ whose middle term we've seen is acyclic. 
Since $W_X^{-1}(\Q) = \Q$, 
the isomorphism $\lim_{\O(\F^c)^{\op}}^{i-1} M^\Q \cong \lim_{\O(\F^c)^{\op}}^{i} M^\R$ forces $i = 1$ by minimality. 

Finally, considering the chain $\sigma = (X)$ in the definition of \Wcontrolled, we see that $\lim^1_{\O(\F^c)^{\op}} M^\R = 0$ by the \Wcontrolled assumption on $M$ after all, and this contradicts the choice of $M$ as a counterexample. 
\end{proof}

We are now ready to prove the main theorem of the paper. 
\begin{theorem}
Assume \cref{main hyp}. 
Let $M$ be a \Wcontrolled $p$-local functor on the centric orbit category of $\F$. 
If $M$ is locally acyclic, then $M$ is acyclic. 
\label{main thm body}
\end{theorem}
\begin{proof}
Fix an $\F$-conjugacy functor $W$ subordinate to $\mathsf{W}$ and satisfying \eqref{iif}--\eqref{centric}. 
Use \cref{W filtration sufficiency} to fix a $W$-filtration 
\[
\varnothing = \Q_0 \subset \Q_1 \subset \cdots \subset \Q_N = \F^c
\]
of the collection of $\F$-centric subgroups,
and set $\R_n = \Q_n\setmin\Q_{n-1}$ for each $n \geq 1$.
Fix $1 \le n \le N$. 
We wish to show that $M^{\R_n}$ is acyclic. 
Use \cref{ext axiom twice} to choose $X_n$ minimal under inclusion in $\R_n$ such that both $X_n$ and $W(X_n)$ are fully $\F$-normalized.
Set $\R = \R_n$, $X = X_n$, $T = N_S(X)$, $\R_X = \R \cap \sub(T)_{\ge X}$, and $\E = N_\F(X)$.

Assume first that $n$ is such that \cref{W-filtration}\eqref{W atomic} holds. 
As $W(X)$ contains its centralizer in $X$ by \eqref{centric}, but is not $\F$-centric, $M^\R$ is acyclic by \cref{case1 3.4}. 

Assume now that \cref{W-filtration}\eqref{W preserves} holds. 
The inclusion $\E^{\R_X} \hookrightarrow \F^\R$ is an equivalence by \cref{comonad char}. 
\cref{1.12} then says that restriction to $\E^\bullet$ followed by truncation at $\R_X$ induces an isomorphism 
\[
\higherlim{\O(\F^c)^{\op}}{*} M^\R \xlra{\cong} \higherlim{\O(\E^\bullet)^{\op}}{*} (M|_{\E^\bullet})^{\R_X}. 
\]
Let $L \colon \O(\E^c)^{\op} \to \mods{\plocints}$ be any functor with $L|_{\E^\bullet} \cong M|_{\E^\bullet}$.
For example, we may take $L$ to be extension of $M|_{\E^\bullet}$ by zero on the $\E$-invariant interval $\E^c \setmin \E^\bullet$. 
As $M$ is locally acyclic (over $1$), $L$ is locally acyclic over $X$ by \cref{locally acyclic controlled inductive}\eqref{locally acyclic inductive}. 
It is also \Wcontrolled over $X$, by \cref{locally acyclic controlled inductive}\eqref{controlled inductive}. 

We have $W^{-1}(\R) = \R$ by \cref{stable slice}, as $W(P) \notin \F^c$ for $P \notin \F^c$, and so $W_X^{-1}(\R_X) = \R_X$ by \cref{stable transfer}.

Since $\E$ is constrained with normal centric subgroup $X$, 
the functor $L^{\R_X}$ is acyclic by \cref{3.3 general fusion}. 
But \cref{les intervals}\eqref{overclosed Q}  (with $\E^\bullet$ in the role of $\Q$) implies that $L^{\R_X}$ has the same cohomology in all degrees as $L^{\R_X}|_{\E^\bullet} = (L|_{\E^\bullet})^{\R_X}$, which is isomorphic to $(M|_{\E^\bullet})^{\R_X}$ by assumption.
Therefore, $M^{\R_n}$ is acyclic. 
As this holds for each $n$, induction on $n$ using the short exact sequences $0 \to M^{\R_n} \to M^{\Q_n} \to M^{\Q_{n-1}} \to 0$ of \cref{les intervals}\eqref{Q cup R} shows that $M = M^{\Q_N}$ is acyclic. 
\end{proof}

We end this section with some formal properties of the two classes of functors and a general version of \cref{controlled p odd}.

\begin{lemma}
The class of functors locally acyclic over a fixed normal subgroup is closed under extensions and cokernels of monomorphisms in the class. 
\label{coresolving locally acyclic}
\end{lemma}
\begin{proof}
This follows from the exactness of the restriction functor (to the opposite of the orbit category of the normalizer of a normal chain), as acyclicity is a property closed under extensions and cokernels of monomorphisms. 
\end{proof}

\begin{lemma}
Let $\mathsf{W}$ be a local family of subconjugacy functors for the saturated fusion system $\F$. 
The class of $p$-local functors \Wcontrolled over a fixed normal subgroup of $\F$ is closed under subfunctors and extensions. 
\label{controlled resolving}
\end{lemma}
\begin{proof}
Let $0 \to M' \to M \to M'' \to 0$ be an exact sequence of functors on the centric orbit category. 
Consider a fully $\F$-normalized normal chain having last term $Q$ (with the fixed normal subgroup contained in the first term). 
Let $\E$ be the normalizer of the chain on the subgroup $T$,
set $\R = \{P \in \sub(T)_{\ge Q} \mid W_Q(P) = Q\}$, and assume $T \notin \R$. 
Restriction and truncation are both exact. A portion of the resulting long exact sequence is 
\begin{equation}
\label{controlled seq}
\higherlim{\O(\E^\bullet)^{\op}}{ } (M''|_{\E^\bullet})^{\R} \to \higherlim{\O(\E^\bullet)^\op}{1} (M'|_{\E^\bullet})^\R \to \higherlim{\O(\E^\bullet)^\op}{1} (M|_{\E^\bullet})^\R \to \higherlim{\O(\E^\bullet)^\op}{1} (M''|_{\E^\bullet})^\R. 
\end{equation}
Thus $M$ is \Wcontrolled if $M'$ and $M''$ are. 
If $M$ is \Wcontrolled, then $T \notin \R$ implies the first term in \eqref{controlled seq} is zero by \cref{les intervals}\eqref{weak initial}, and this implies $M'$ is \Wcontrolled. 
\end{proof}

\begin{corollary}
Assume \cref{main hyp}, and let $M$ be a \Wcontrolled $p$-local functor on the centric orbit category of $\F$. 
Then every functor in $\Filt(\Sub(M))$ is \Wcontrolled, and every locally acyclic functor in $\Filt(\Sub(M))$ is acyclic. 
\label{filt sub general}
\end{corollary}
\begin{proof}
The first statement follows from \cref{controlled resolving}, and the second then follows from \cref{main thm body}. 
\end{proof}

\section{Motivating examples and applications}\label{examples}
In this section we give examples of locally acyclic and controlled functors and finish the proof of \cref{controlled p odd}.
With regard to controlled functors, our examples are for the family $\mathsf{J}$ of \cref{family J}. Throughout this section, $\F$ is a saturated fusion system on a finite $p$-group $S$. 

The following lemma, whose proof is similar to \cref{locally acyclic controlled inductive}, says that in order to check either of these conditions for $M$, it would suffice to assume $\F$ is constrained with normal centric subgroup $Q$ and show $M$ satisfies the condition for the chain $\sigma=(Q)$ only.

\begin{lemma}
Let $M$ be a $p$-local functor on the centric orbit category of $\F$, let $\E$ be the normalizer on $T$ of a fully $\F$-normalized normal chain of $\F$-centric subgroups with last term $Q$, and let $L$ be a $p$-local functor on the centric orbit category of $\E$ such that $L|_{\E^\bullet} \cong M|_{\E^{\bullet}}$. Then
\begin{enumerate}[label=\textup{(\arabic*)}, ref=\arabic*]
\item $\lim_{\O(\E^\bullet)^{\op}}^* M|_{\E^\bullet} \cong \lim_{\O(\E^c)^\op}^* L^{\sub(T)_{\ge Q}}$, and
\item $\lim_{\O(\E^\bullet)^{\op}}^* (M|_{\E^\bullet})^{\R} \cong \lim^*_{\O(\E^c)^{\op}} L^\R$ for any $\E$-invariant interval $\R$ contained in $\sub(T)_{\ge Q}$. 
\end{enumerate}
\label{locally acyclic controlled reduction}
\end{lemma}
\begin{proof}
This is similar to part of the proof of \cref{locally acyclic controlled inductive}. 
For the first statement, the quotient map $M|_{\E^\bullet} \to (M|_{\E^\bullet})^{\sub(T)_{\ge Q}}$ induces an isomorphism on higher limits by \cref{Q normal}.
Also, \cref{les intervals}\eqref{overclosed Q} (with $\E^\bullet$ in place of $\Q$) implies that restriction to $\O(\E^\bullet)^{\op}$ induces an isomorphism
\[
\higherlim{\O(\E^c)^{\op}}{*} L^{\sub(T)_{\ge Q}} \xlra{\cong} \higherlim{\O(\E^\bullet)^{\op}}{*} L^{\sub(T)_{\ge Q}}|_{\E^\bullet},
\]
and $L^{\sub(T)_{\ge Q}}|_{\E^\bullet} = (L|_{\E^\bullet})^{\sub(T)_{\ge Q}}$ is isomorphic to $(M|_{\E^\bullet})^{\sub(T)_{\ge Q}}$ by assumption. 

For the second statement, restriction to $\O(\E^\bullet)^{\op}$ likewise induces an isomorphism from the higher limits of $L^\R$ to those of $L^\R|_{\E^\bullet} = (L|_{\E^\bullet})^\R \cong (M|_{\E^\bullet})^\R$. 
\end{proof}

\subsection{Examples of locally acyclic functors}
The main sources of locally acyclic functors are functors related to contravariant parts of Mackey functors.
As a consequence of the next lemma, the functors $\Omega_{k}\Z_\F$ and $\mho^k\Z_\F$ for $k \ge 0$, as well as direct sums of compositions of these (e.g. $\Z_\F \oplus \Z_\F \oplus \Omega_2\mho^1\Z_\F \oplus \mho^1\Omega_2\Z_\F$), are all locally acyclic.

\begin{lemma}
The center functor $\Z_\F$ is locally acyclic. 
More generally, for each additive endofunctor $F$ of the category of finite abelian $p$-groups and group homomorphisms, $F \circ \Z_\F$ is locally acyclic. 
\label{center functor la}
\end{lemma}
\begin{proof}
By \cref{locally acyclic controlled reduction}, we can assume $\F$ is constrained with normal centric subgroup $Q$
and show that $F\Z_\F = F \circ \Z_\F$ is acyclic.
For $F = \id$, this is \cite[Proposition~4.2]{BCGLO2005}. 
The same argument, which we summarize, works here in the extra generality. 
By \cite[Lemma~2.4]{Oliver2004}, the functor $\O(\F^\Q) \to \O_p(\Out_\F(Q))$ sending $R \in \Q \overset{\defn}{=} \sub(N_S(Q))_{\ge Q}$ to $\Out_R(Q) = R/Q$ and sending a morphism $[\phi] \colon R \to R'$ to the coset $\Out_{R'}(Q)[\phi|_Q]$ is an equivalence of categories. 
Letting $\Phi$ be a quasi-inverse with $\Phi(P/Q) = P$ for each $P$, we see that the functor $\Z_\F\circ \Phi$ sends a subgroup $\bar{P} = P/Q$ of $\Out_S(Q)$ to $Z(P) = C_{Z(Q)}(\bar{P})$. 
Thus, $\Z_\F\circ \Phi$ is isomorphic to the fixed point functor $H^0(-,Z(Q))$. 
The ordinary transfer maps $\tr_P^R\colon Z(P) \to Z(R)$ on fixed points make $H^0(-,Z(Q))$ into a proto-Mackey functor in the sense of Jackowski and McClure \cite[Lemma~5.13]{JackowskiMcClure1992}.
Since $F$ is additive, the restrictions and transfer maps $F(\tr_P^R)$ likewise make $FH^0(-,Z(Q))$ into a proto-Mackey functor (additivity implies the Mackey formula is preserved by $F$). So, $F\Z_\F\circ\Phi$, and hence $F\Z_\F$, is acyclic by \cite[Proposition~5.14]{JackowskiMcClure1992}. 
\end{proof}

\begin{remark}[Restrictions of contravariant parts of Mackey functors]
Taking centers is not functorial on all subgroups, so the assignment $P \mapsto Z(P)$ does not define a contravariant functor on the full orbit category $\O(\F)$. 
Let $(M^*,M_*)$ be a Mackey functor on $\O(\F)$ with values in $\mods{\plocints}$ (see \cite{DiazPark2015}).
The restriction $M^*|_{\O(\F^c)^{\op}}$ of the contravariant part is locally acyclic by arguments similar to the proof of \cref{center functor la}.
It has recently been shown that this restriction is acyclic \cite{ZhangZhangSharpness}, but this does not imply local acyclicity; see \cref{locally acyclic not acyclic}. 
\end{remark}

\begin{example}[An acyclic functor that is not locally acyclic]
\label{locally acyclic not acyclic}
Let $T = C_8 \times C_8 = \gen{t_1,t_2}$, let $H \cong \gen{a} \times \Sigma_3$ be the subgroup of $\Aut(T)$ generated by 
$a = [\begin{smallmatrix}-1&0\\0&-1\end{smallmatrix}]$, $b = [\begin{smallmatrix}0&1\\1&0\end{smallmatrix}]$, $c = [\begin{smallmatrix}0&-1\\1&-1\end{smallmatrix}]$ with respect to the basis $t_1,t_2$, and consider the semidirect product $G = TH$.
Let $P = \Omega_1(T)\gen{a}$ and $Q = \Omega_2(T)\gen{a}$ so that $P \trianglelefteq Q$, and both $P$ and $Q$ are centric in $\F = \F_S(G)$, where $S = T\gen{a,b}$. 
Also, $Q$ is normal in $\F$, and $P$ is fully $\F$-normalized. 
Take $M \colon \O(\F^c)^{\op} \to \mods{\plocints}$ to be the functor defined by $M(Q) = Z(Q)$ and $M(R) = 0$ for $R \ne Q$. 
Thus, $M$ is the atomic subquotient of the center functor supported on $Q^{\F} = \{Q\}$. 
Since $\Out_\F(Q) = N_G(Q)/Q \cong \Sigma_4$ has $\Out_T(Q)$ as a nontrivial normal $2$-subgroup,  $\lim^*_{\O(\F^c)^{\op}} M \cong \Lambda^*(\Out_\F(Q),M(Q)) = 0$ by \cref{op lambda vanish}. 
Looking now at the normal chain $\sigma = (P \le Q)$, we have $N_G(\sigma) = Q\gen{b,c}$ as $T$ does not normalize $P$.  Thus, $\Out_{N_\F(\sigma)}(Q) = N_G(\sigma)/Q \cong \Sigma_3$ with natural action on $Z(Q) = \Omega_1(T)$, and this implies $\lim^1 M|_{N_\F(\sigma)^\bullet} \cong \Lambda^1(\Out_{N_\F(\sigma)}(Q), Z(Q)) \cong \mathbb{Z}/2\mathbb{Z}$ by \cite[Proposition~6.3]{JackowskiMcClureOliver1992II}. 
\end{example}

\subsection{Showing that a functor is \texorpdfstring{\Wcontrolled}{W-controlled}}

\subsubsection{Setup}
As we saw in \cref{locally acyclic controlled reduction}, showing that a functor is \Wcontrolled for a local family $\mathsf{W}$ of subconjugacy functors comes down to the case $\F$ constrained, with normal centric subgroup $X$ say. 
Let $M$ be a $p$-local functor on the centric orbit category of $\F$ vanishing outside $\sub(S)_{\ge X}$ (an assumption justified by \cref{Q normal}) and such that $\lim^1 M = 0$, let $\Q \subseteq \sub(S)_{\ge X}$ be an $\F$-invariant interval with $S \in \Q$, and set $\R = \sub(S)_{\ge X}\setmin \Q$.
By \cref{les intervals}\eqref{weak initial}, $\lim M^\R = 0$, so the lowest part of the long exact sequence corresponding to the short exact sequence $0 \to M^\R \to M \to M^\Q \to 0$ is 
\[
0 \lra \higherlim{\O(\F^c)^\op}{ } M \lra \higherlim{\O(\F^c)^\op}{ } M^\Q \lra \higherlim{\O(\F^c)^\op}{1} M^\R \lra 0,
\]
and we are interested in showing $\lim^1 M^\R = 0$ for certain choices of $\Q$ and $\R$. 

Let $G = \Out_\F(X)$ and $G_\Q \subseteq G$ be the subset of those $g \in G$ such that $g = [\phi]$ for some $\phi \in \Aut_\F(X)$ that extends in $\F$ to a morphism defined on $Q$ for some $Q \in \Q$. 
By a short argument using the extension axiom in $\F$, $G_\Q$ is the set of those $g \in \Out_\F(X)$ for which there is $Q \in \Q$ such that $g\Out_Q(X)g^{-1} \le \Out_S(X)$.

Since $S \in \Q$, we have maps $\lim M \to C_{M(X)}(G)$ and $\lim M^\Q \to C_{M(X)}(G_{\Q})$ given in both cases by $\res^S_X \circ \pr_S$, where we write $\res^S_X$ for $M(\incl_X^S)$. 
This gives a commutative square 
\begin{equation}
\begin{tikzcd}
\higherlim{\O(\F^c)^\op}{ } M \rar \dar & \higherlim{\O(\F^c)^\op}{ } M^\Q \dar\\
C_{M(X)}(G) \rar & C_{M(X)}(G_\Q)
\end{tikzcd}
\label{control comparison}
\end{equation}

\begin{lemma}
If the $M$-restriction maps between subgroups of $\sub(S)_{\ge X}$ are injections, then \eqref{control comparison} is a pullback. 
Thus, $\lim^1 M^\R = 0$ for such an $M$ if $C_{M(X)}(G) = C_{M(X)}(G_\Q)$, and especially if $C_{M(X)}(G) = C_{M(X)}(N_G(J))$ for some $J \in \{\Out_Q(X) \mid Q \in \Q\}$. 
\label{preserve monos}
\end{lemma}
\begin{proof}
The last statement follows as isomorphisms are stable under pullback and $N_G(J) \subseteq G_\Q \subseteq G$, so we need to prove the first. 
The horizontal maps are injections, and the hypothesis implies that the vertical maps are as well ($\pr_S$ is automatically injective, as each object in $\O(\F^c)^{\op}$ receives a morphism from $S$). 
Thus, given a stable element $(z_Q)_{Q \in \Q}$ with $\res^S_X z_S \in C_{M(X)}(G)$, we just need to show that $(z_P)_{P \in \sub(S)_{\ge X}}$ is stable, where $z_P = \res_P^S z_S$. 
Fix a morphism $\phi\colon P \to P'$ in $\O(\F^c)$ between subgroups containing $X$, and let $\phi|_X$ be any
two-sided restriction of $\phi$ to $X$. 
(There are several such restrictions in the orbit category in correspondence with $P'/X$, but they all act the same on the image of $\res_X^{P'}$.)
Then $\res_X^P M(\phi)(z_{P'}) = M(\phi|_X)\res_{X}^{P'}(z_{P'})$ and $\res_X^P z_P$ are equal by assumption, so $M(\phi)(z_{P'}) = z_P$ by injectivity of $\res_X^P$. 
\end{proof}

\subsubsection{Control of fixed points by \texorpdfstring{$p$}{p}-local subgroups}
Lemma~\ref{preserve monos} now reduces showing that a $p$-local functor $M$ with injective $M$-restriction maps is \Wcontrolled to the task of finding a suitable subgroup $H$ of $G$ such that $H \subseteq G_\Q \subseteq G$ and $C_{M(X)}(H) = C_{M(X)}(G)$. 
This task was taken up in \cite{GlaubermanLynd2016} building on Glauberman's work \cite[Theorem~A1.4]{Glauberman1971}, and we recall and motivate some of that here. 

Let $G$ be a finite group, $D$ a right $\plocints[G]$-module with action in the exponent, and $T$ a Sylow $p$-subgroup of $G$, such as $\Out_\F(X)$, $M(X)$, and $\Out_S(X)$ above. 
We are looking for $p$-local subgroups $H \leq G$ that \emph{control $G$-fixed points} on $D$, i.e., $C_D(H) = C_D(G)$. 
To show this, we look for situations where the relative trace map $\tr_H^G \colon C_D(H) \to C_D(G)$, $d \mapsto \prod_{Hg} d^g$, written multiplicatively, happens to be an isomorphism.
As a first step, we look for $H$ of $p'$-index in $G$, in order that the composite $\tr_H^G \r_H^G$ (which is multiplication by the index) is invertible and hence $\tr_H^G$ is at least surjective. 
So $H$ should contain the Sylow $p$-subgroup $T$ of $G$.

Since restriction maps on fixed points are injective, in order to look for $H$ with $\tr_H^G$ injective, we are welcome to restrict $\r_J^G\tr_H^G$ to a suitable subgroup $J$ and check that the composite is injective. 
We decompose the Mackey formula
\[
\r_J^G \tr^G_H = \sum_{HgJ} \tr_{H^g \cap J}^J c_g \r_{H \cap { }^g\!J}^{H}.
\]
into two sums corresponding to $HgJ = Hg$ and $HgJ \neq Hg$. 
If we choose $J$ to be a $p$-group, then there are $p'$-many terms in the first sum of the form $\r_{J}^{H^g}c_g$, while each term in the second involves a transfer $\tr_{H^g \cap J}^J$ from a proper subgroup of $J$. 
Thus, again as $\r_{J}^{H^g}$ is injective, we see if we choose $J$ such that 
\begin{enumerate}
\item $J$ has a unique fixed point on $H\backslash G$, which we may as well take to be $H$, and 
\item all transfers from proper subgroups of $J$ vanish, 
\end{enumerate}
then $\r_J^G\tr_H^G$ is injective and hence so is $\tr_H^G$. 

Now for $H = N_G(J)$, (1) means that $J$ is weakly closed in $H$ with respect to $G$, or equivalently that $J$ is weakly closed in $T$ with respect to $G$. 
For (2), we arrange that $J$ is generated by suitable elements or subgroups acting with small nilpotency on $D$, or more generally on $\Omega_1(D)$. 

The above discussion motivates the statement and proof of Theorem~7.3 of \cite{GlaubermanLynd2016}, which we state next. 

\begin{theorem}[{\cite[Theorem~7.3]{GlaubermanLynd2016}}]
Suppose $G$ is a finite group, $T$ is a Sylow $p$-subgroup of $G$, and $D$ is an abelian $p$-group on which $G$ acts. 
Let $\A$ be a nonempty set of subgroups of $T$ and set $J = \gen{\A}$.
Assume that $J$ is weakly closed in $T$ with respect to $G$, and also that the relative trace maps $\tr_{A_0}^{A}\colon C_{\Omega_1(D)}(A_0) \to C_{\Omega_1(D)}(A)$ vanish for each $A \in \A$ and each proper subgroup $A_0$ of $A$. 
Then $C_D(N_G(J)) = C_D(G)$. 
\label{norm arg}
\end{theorem}

We will only need the following two basic facts about vanishing of relative trace maps.  
\begin{lemma}
Let $A$ be an abelian $p$-group acting faithfully on an abelian $p$-group $D$, and set $V = \Omega_1(D)$. 
If $p$ is odd and $A$ acts quadratically on $D$, or if $p = 2$ and $A$ is a nontrivial best offender on $D$ minimal under inclusion and of order at least $4$, then $\tr_{A_0}^A\colon C_V(A_0) \to C_V(A)$ is zero for every proper subgroup $A_0$ of $A$. 
\label{rel trace}
\end{lemma}
\begin{proof}
The first statement is Lemma~3.1(a) of \cite{GlaubermanLynd2016}, as $A$ acts quadratically on $V$. 
For $A$ as in the second, $A$ acts quadratically on $D$ by \cref{best offender lemma}\eqref{timmesfeld}, so the claim holds by Lemma~3.1(b) of \cite{GlaubermanLynd2016} when $|A:A_0| \ge 4$. 
If $|A:A_0| = 2$, then $A_0$ is nontrivial and so is not a best offender by minimality of $A$. 
As each subgroup $B$ of $A_0$ satisfies $|B||C_D(B)| \le |A||C_D(A)|$, this means $|A_0||C_D(A_0)| < |A||C_D(A)|$, so $C_D(A_0) = C_D(A)$. 
Hence $C_V(A_0) = C_V(A)$, and the claim holds by the same lemma. 
\end{proof}

\subsection{Examples of \controlled functors}

When $p$ is odd, the following proposition for the center functor is essentially \cite[Proposition~3.9]{GlaubermanLynd2016}, and the proof is the same.
\begin{proposition}
$\mho^1\Z_\F$ is \controlled. 
If $p$ is odd, then $\Z_\F$ is \controlled.
\label{center functor controlled}
\end{proposition}
\begin{proof}
By \cref{locally acyclic controlled reduction}, we may assume $\F$ is constrained with normal centric subgroup $X$ and
$S$ is not in $\R = \{R \in \sub(S)_{\ge X} \mid J_X(R) = X\}$, where $J_X$ is as in \cref{best offenders}.
Let $\A \subseteq \sub(S/C_S(Z(X)))$ be the collection of best offenders on $Z(X)$.
We keep the notation of the Setup above; in particular, $G = \Out_\F(X)$ and $\Q = \sub(S)_{\ge X} \setmin \R$.
Let $\A^\circ\subseteq \A$ be the collection of nontrivial best offenders that are minimal under inclusion.
By \cref{best offender lemma}\eqref{timmesfeld} each member of $\A^\circ$ acts quadratically on $Z(X)$. 
Finally, let $M$ be $\mho^1\Z_\F$ or $\Z_\F$, so that $\lim^1 M = 0$ by \cref{center functor la}.

Set $C = C_S(Z(X))$, and assume first that $C > X$. 
Then $J_X(C) = C$, so $C \in \Q$. 
The subgroup $K = C_G(Z(X))$ is normal in $G$, and $\Out_C(X) = K \cap \Out_S(X)$ is a Sylow $p$-subgroup of $K$, so $G = KN_G(\Out_C(X))$ by a Frattini argument. 
As $K$ centralizes $M(X) \le Z(X)$, we have $C_{M(X)}(N_G(\Out_C(X))) = C_{M(X)}(G)$, and therefore $\lim^1_{\O(\F^c)^{\op}} M^\R = 0$ by \cref{preserve monos}. 
Assume now that $C = X$, so that $T = \Out_S(X)$ acts faithfully on $Z(X)$ and $\A \subseteq \sub(T)$. 
Since $S \notin \R$, we have $J_X(S) \in \Q$, and this means $\A^\circ$ is nonempty. 

Consider the case that $p$ is an odd prime, and take $M = \Z_\F$. 
Let $J = \gen{\A^\circ} \le T$. 
As each member of $\A^\circ$ acts quadratically on $Z(X)$ and $J$ is weakly closed in $T$ with respect to $G$, 
\cref{rel trace} and \cref{norm arg} give $C_{Z(X)}(N_G(J)) = C_{Z(X)}(G)$. 
Therefore $\lim^1_{\O(\F^c)^{\op}} M^\R = 0$ by \cref{preserve monos}. 

In considering the subfunctor $M = \mho^1\Z_\F$ of $\Z_\F$, we can use \cref{controlled resolving} and the previous paragraph when $p$ is odd, so we may assume $p = 2$. 
Since $M$ is a subfunctor of $\Z_\F$, $M$-restriction maps are injective, so \cref{preserve monos} reduces us to showing fixed points in $M(X)$ are controlled by some $p$-local subgroup $N_G(J)$ of $G=\Out_\F(X)$. 
By \cref{rel trace} and \cref{norm arg}, if some member of $\A^\circ$ is of order at least $4$, then for $\B$ the set of such and $J = \gen{\B}$, which is weakly closed in $T$ with respect to $G$, we have $C_{Z(X)}(N_G(J)) = C_{Z(X)}(G)$, and so also $C_{M(X)}(N_G(J)) = C_{M(X)}(G)$. 
This reduces us to the situation in which each member of $\A^\circ$ is of order $2$, where we set $J = \gen{\A^\circ} \le T$. 
Now $[M(X),A] = 1$  for each $A \in \A^\circ$ by \cref{quadratic omeg mho}, and hence $J \leq C_T(M(X))$. 
Since $\A$ is invariant under $G$-conjugacy in $T$, the subgroup $J$ is weakly closed in $T$ with respect to $G$, and thus $N_G(C_T(M(X))) \leq N_G(J)$. 
So 
\[
G = C_G(M(X)) N_G(C_T(M(X))) = C_G(M(X))N_G(J)
\]
by a Frattini argument, and hence $C_{M(X)}(N_G(J)) = C_{M(X)}(G)$ in this case as well. 
\end{proof}

\subsection{Applications and special cases} 

We can now specialize to the proof of \cref{controlled p odd}. 
\begin{theorem}
Every locally acyclic functor in $\Filt(\Sub(\mho^1\Z_\F))$ is acyclic. 
If $p$ is odd, then every locally acyclic functor in $\Filt(\Sub(\Z_\F))$ is acyclic. 
\label{main thm 2}
\end{theorem}
\begin{proof}
This follows from \cref{filt sub general} and \cref{center functor controlled}, as \cref{main hyp} holds for the local family $\mathsf{J} = (J_Q)$ and the conjugacy functor $W = J$ by \cref{acyclic graph examples} and \cref{family J}. 
\end{proof}

Recall that the center $Z(\F) \cong \lim^0 \Z_\F$ of the fusion system $\F$ is the subgroup of $Z(S)$ consisting of those $z$ such that each morphism $\phi \colon P \to Q$ in $\F$ has an extension to a morphism $\tilde{\phi}\colon P\gen{z} \to Q\gen{z}$ with $\tilde{\phi}(z) = z$. 

We record some special cases of the theorem.
\begin{corollary}
\label{limAgemo}
Let $F$ be an additive subfunctor of the identity on the category of finite abelian $p$-groups and group homomorphisms. 
\begin{enumerate}[label=\textup{(\arabic*)}, ref=\arabic*]
\item $\lim^i_{\O(\F^c)^{\op}} F\mho^1\Z_\F = 0$ for all $i \geq 1$, and $\lim^0_{\O(\F^c)^{\op}} F\mho^1\Z_\F = F\mho^1Z(S) \cap Z(\F)$.
\item If $p$ is odd, then $\lim^i_{\O(\F^c)^{\op}} F\Z_\F = 0$ for all $i \geq 1$, and $\lim^0_{\O(\F^c)^{\op}} F\Z_\F = FZ(S) \cap Z(\F)$.
\end{enumerate}
\end{corollary}

\begin{corollary}
\label{limOmega}
For each positive integer $k$, we have $\lim^i \Omega_k\Z_\F = 0$ for all $i \geq 2$.  
Also, $\lim \Omega_k\Z_\F = \Omega_kZ(\F)$, and the inclusion of $\Omega_k\Z_\F$ into $\Z_\F$ induces an exact sequence
\[
0 \to (\mho^kZ(S) \cap Z(\F))/\mho^kZ(\F)  \to {\lim}^1 \Omega_k\Z_\F \to {\lim}^1 \Z_\F \to 0. 
\]
In particular, $Z(S)$ splits over $Z(\F)$ if and only if the map $\lim^1 \Omega_1\Z_\F \to \lim^1 \Z_\F$ is an isomorphism, and 
$\mho^1Z(S)$ splits over $\mho^1Z(S) \cap Z(\F)$ unconditionally.
\end{corollary}
\begin{proof}
By \cref{limAgemo} and the vanishing of $\lim^i \Z_\F$ for $i \ge 2$ \cite{Oliver2013, GlaubermanLynd2016}, the long exact sequence corresponding to the short exact sequence
\[
0 \to \Omega_k\Z_\F \to \Z_\F \xra{p^k} \mho^k\Z_\F \to 0
\]
gives us the vanishing of the higher limits.
The bottom of it has the form
\[
0 \to \Omega_kZ(\F) \to Z(\F) \xra{p^k} \mho^kZ(S) \cap Z(\F) \to {\lim}^1\Omega_k\Z_\F \to {\lim}^1\Z_\F \to 0. 
\]
where the map $Z(\F) \to \mho^kZ(S) \cap Z(\F)$ is powering by $p^k$, and this has image $\mho^kZ(\F)$. 

If $Z(S)$ splits as a product $Z(\F) \times K$, then $\mho^kZ(S) = \mho^kZ(\F) \times \mho^kK$, and so $\mho^kZ(S) \cap Z(\F) = \mho^kZ(\F)$. 
Conversely, assume this equality holds for each $k$, and let $xZ(\F)$ be an element of order $p^k$ in $Z(S)/Z(\F)$. 
Then $x^{p^k} \in \mho^kZ(S) \cap Z(\F) = \mho^kZ(\F)$, so $x^{p^k} = z^{p^k}$ for some $z \in Z(\F)$, and $xz^{-1}$ is an element of order $p^k$ in the coset $xZ(\F)$. 
Choosing such an element for each generator of a cyclic direct factor of $Z(S)/Z(\F)$, we obtain generators for a complement to $Z(\F)$ in $Z(S)$.  

It remains to show that the equality for $k = 1$ implies the equality for each $k$, and to prove the last statement.
Fix $k \ge 1$ and consider the short exact sequence
\[
0 \to \Omega_k\mho^1\Z_\F \to \mho^1\Z_\F \xra{p^k} \mho^{k+1}\Z_\F \to 0.
\]
The first term is acyclic by \cref{limAgemo}, and so powering by $p^k$ maps $\mho^1Z(S) \cap Z(\F)$ onto $\mho^{k+1}Z(S) \cap Z(\F)$. 
Thus, if $\mho^1Z(S) \cap Z(\F) = \mho^1Z(\F)$, then $\mho^{k+1}Z(S) \cap Z(\F) = \mho^{k+1}Z(\F)$ for each $k$. 
Finally, setting $A = \mho^1Z(S)$ and $B = A \cap Z(\F)$, we have shown $\mho^kA \cap B = \mho^kB$ for each $k$, and the argument above gives a complement to $B$ in $A$.
\end{proof}

\begin{remark}
It was shown in \cite[Theorem~1.4]{GlaubermanLynd2026} that $Z(S)$ splits over $Z(\F)$ when $p$ is odd. 
\cref{limOmega} gives a new proof of this, since $\lim^1 \Omega_k\Z_\F = 0$ for each $k$ when $p$ is odd by \cref{limAgemo}. 
It also splits surprisingly often when $p = 2$, but not always \cite{GlaubermanLynd2026}. 
(When $G$ is a finite group with $O_{2'}(G) = 1$ and $\F = \F_S(G)$, the $Z^*$-theorem \cite{Glauberman1966} says $Z(\F) = Z(G)$, and so the statement is that $Z(S)$ splits over $Z(G)$ surprisingly often.)
For example, when $p = 2$ and $\Z_\F$ is \controlled, each $\Omega_k\Z_\F$ is \controlled by \cref{controlled resolving} and so is acyclic by \cref{center functor la} and \cref{main thm}, and hence $Z(S)$ splits over $Z(\F)$ by \cref{limOmega}. 

The surjectivity of the map $\lim^1 \Omega_k\Z_\F \to \lim^1 \Z_\F$ in \cref{limOmega} also follows from \cite[Theorem~1.3]{GlaubermanLynd2021}: by the splitting over 1-coboundaries there, each class in $\lim^1 \Z_\F$ is represented by a cocycle of order at most $2$, which thus has values in $\Omega_1\Z_\F$. 
\label{Z split}
\end{remark}

\appendix

\section{Group theoretical lemmas}

\begin{lemma}
\label{quadratic omeg mho}
Let $A$ be an abelian $p$-group acting on the abelian $p$-group $D$.
If $[D,A,A] = 1$, then $[\mho^1(D), \Omega_1(A \textup{ mod } C_A(D))] = 1$. 
\end{lemma}
\begin{proof}
Let $d^p \in \mho^1(D)$ and $a \in A$ with $a^p \in C_A(D)$.
Since the action of $A$ on $D$ is at most quadratic, $[d,a]$ commutes with $a$ (and $d$) in the semidirect product $DA$. 
Thus, $1 = [d,a^p] = [d,a]^p = [d^p,a]$ by \cite[Lemma~2.2.2(i)]{Gorenstein1980}. 
\end{proof}

\begin{lemma}
Let $A$ be a subgroup of automorphisms of a finite $p$-group $Q$, and let $P$ be a nontrivial proper $A$-invariant, normal subgroup of $Q$ such that $C_Q(P) \le P$. 
If $a \in A$ centralizes $P$, then $a \in O_p(A)$. 
\label{centric centralizing}
\end{lemma}
\begin{proof}
Working in the semidirect product of $Q$ by $A$, we have $[[Q,P],a] = 1 = [[P,a],Q]$. 
By the Three Subgroups Lemma, $[[a,Q],P] = 1$, which means that $[a,Q] \le C_Q(P) \le P$, i.e. $a$ acts trivially on $Q/P$. 
This shows that $a$ acts trivially on successive quotients of the $A$-invariant normal series $1 < P < Q$, and so 
$a \in O_p(A)$ by \cite[Corollary~5.3.3]{Gorenstein1980}. 
\end{proof}

\section*{Acknowledgements}
I thank George Glauberman for early insights on the topics of this paper. 
We've often thought about how to generalize the existence and uniqueness argument, usually in the context of the sharpness conjecture.
As I mentioned earlier, the conjugacy functor $W$ and the local family $\mathsf{W}$
of subconjugacy functors bear only the loose relationship of the former being included in the latter in some sense. 
This insight, which turned into the property of $W$ being ``subordinate'' to $\mathsf{W}$,
should be attributed to him.

I would like to thank the Isaac Newton Institute for Mathematical Sciences, Cambridge, for support and hospitality during the programme Groups, representations and applications, where early work on this paper was undertaken. 
This work was supported by EPSRC grant no EP/R014604/1. 

\section*{AI Declaration}

This paper was hand-written entirely by me up to a draft of the final
manuscript on December 18, 2026.  On two instances before the final draft was
completed, a consultation with an LLM resulted in a material change (for the
better) in the mathematics of the paper: (1) Claude Fable 5.1 via Claude Code
was consulted on September 19, 2026 to ask for a fix for a gap in the proof of
a previous version of \cref{locally acyclic controlled inductive}\eqref{locally
acyclic inductive}.  The recommendation was to make the definition of locally
acyclic relative to a normal subgroup $X$ of $\F$ and restate the lemma in the
current form, after which the existing proof went through. This had a knock-on
effect for the definition of \Wcontrolled which I relativized in the same way.
(2) The definition of $\Gamma_W^\Q$ was suggested to me in a web chat with Claude
Opus 5.5 High on October 23, 2026, along with a sketch of an argument as to its
relevance for the existence of a $W$-filtration. 

After the final draft manuscript was completed, I initiated a git repository
and engaged with Fable 5.2 on Claude Code to resolve some inconsistencies in
notation and terminology and to check references, after which I asked for an
audit for correctness. This resulted in a number of corrections, including an
added hypothesis of idempotency in \cref{main prehyp} which I had implicitly 
used, substantive corrections and improvements to \cref{tot ord}, and a
slight strengthening of one direction of the original \cref{W filtration sufficiency}
(the necessity of $W$ satisfying \eqref{interval property} on $\Q$, which is
not required for applications). It led to a couple of additions, including a
characterization of the splitting of $Z(S)$ over $Z(\F)$ in the last part of
\cref{limOmega}, whereas before I only had one direction about splitting
implying the map on $\lim^1$ was an isomorphism. 

I asked GPT Astra 6.3 Pro on the web for a follow-up audit for correctness and
novelty. There were fewer changes based on this audit, but \cref{limOmega} and
the remark after it were further improved. 

I reviewed each edit arising from the audits. The substantive edits I
wrote or rewrote myself; others, especially search-and-replace edits,
rearrangements, and some short corrections and additions, I reviewed carefully
and accepted as proposed. 

\bibliographystyle{amsalpha}{ }
\bibliography{/home/justin/work/math/research/mybib.bib}

\end{document}